\documentclass[12pt,a4paper]{article}
\usepackage{multirow}

\usepackage[dvips]{graphicx}
\usepackage{latexsym,amsmath,amsfonts,amscd}
\usepackage{epsfig}
\usepackage{indentfirst}
\usepackage{verbatim}
\usepackage{color}
\usepackage{colordvi}
\usepackage{tikz}
\usepackage{array}
\usepackage{amssymb}
\usepackage{xcolor}
\usepackage{colortbl}
\usepackage{booktabs}
\usepackage{caption}

\DeclareCaptionFormat{centerlabel}{%
	\makebox[\linewidth][c]{#1}\par
	#3\par
}

\begin{document}

\baselineskip=2pc

\begin{center} 
	{\large \bf {A Fifth-Order Finite Volume HWENO Method for Hyperbolic Conservation Laws on Curved-edge Meshes\footnote{This work was partially supported by National Key R\&D Program of China (Grant No.~2022YFA1004500), Postdoctoral Fellowship Program and China Postdoctoral Science Foundation (Grant No.~BX2026001).}}}
\end{center}

\vspace{.08in}

\centerline{
	Linhao Zhu$^{*}$, Chaoyi Cai$^{\dagger}$, Zhuang Zhao$^{\ddagger}$, Jianxian Qiu$^{\S}$
}

% Author information
\begingroup
\renewcommand{\thefootnote}{\fnsymbol{footnote}}

\footnotetext[1]{
	School of Mathematical Sciences, Xiamen University,
	Xiamen 361005, Fujian, People's Republic of China.
	Email: zhulinhao@stu.xmu.edu.cn.
}

\footnotetext[2]{
	Institute of Applied Physics and Computational Mathematics, National Key Laboratory of Computational Physics, 100088, Beijing, People's Republic of China.
	Email: caichaoyi@stu.xmu.edu.cn.
}

\footnotetext[3]{
	School of Mathematical Sciences and Fujian Provincial Key Laboratory of
	Mathematical Modeling and High-Performance Scientific Computing,
	Xiamen University, Xiamen 361005, Fujian,
	People's Republic of China.
	Email: zzhao@xmu.edu.cn.
}

\footnotetext[4]{
	Corresponding author.
	School of Mathematical Sciences and Fujian Provincial Key Laboratory of
	Mathematical Modeling and High-Performance Scientific Computing,
	Xiamen University, Xiamen 361005, Fujian,
	People's Republic of China.
	Email: jxqiu@xmu.edu.cn.
}

\endgroup

\vspace{.1in}

\baselineskip=1.8pc

\centerline{\bf Abstract}

Flow past a circular cylinder is a canonical bluff-body problem and a demanding test of high-order compressible-flow solvers: its curved slip wall requires compatible treatment of geometry, reconstruction, and numerical-flux dissipation to avoid boundary-induced order loss. {Therefore}, a high-order curved-edge discretization is essential, since straight-sided wall approximations can cause geometric errors to dominate. {To address this issue,} we develop a fifth-order moment-based Hermite weighted essentially non-oscillatory scheme (HWENO) for two-dimensional hyperbolic conservation laws on curved-edge meshes. {Specifically,} the scheme is constructed directly on the physical mesh. {First,} in interior cells the standard compact HWENO reconstruction is employed, while near the boundary a one-sided interior stencil is adopted. {Second,} by combining the reconstructed interior trace with the local reflective boundary condition, the exterior state at each wall quadrature point is constructed with high-order accuracy. {Crucially, to assess the impact of the numerical flux on boundary accuracy,} we perform a perturbation analysis of the numerical-flux dissipation projected onto the contact/shear subspace. This analysis reveals that approximate Riemann solvers resolving only acoustic waves (Lax–Friedrichs, HLL) introduce excessive dissipation near reflective walls, leading to order degradation, whereas solvers that individually resolve the contact wave (Roe, HLLC) preserve the designed fifth-order accuracy. {Finally,} numerical experiments for scalar conservation laws and the Euler equations confirm that the proposed method achieves fifth-order accuracy on curved-edge meshes and, for steady-state problems with curved reflective boundaries, enables residual convergence to machine precision.


\pagenumbering{arabic}

\newpage

\baselineskip=2pc

\section{Introduction}
\label{sec1}
\setcounter{equation}{0}
\setcounter{figure}{0}
\setcounter{table}{0}
The treatment of complex geometries with curved boundaries is an important issue in high-order numerical methods for hyperbolic conservation laws~\cite{Thompson1985,HandbookGrid1999,KrivodonovaBerger2006}. If such geometries are approximated by uniform meshes, the geometric errors in cell areas, local normals, boundary quadrature, and numerical fluxes may become the limiting factors for the overall accuracy of a high-order scheme~\cite{Colella2011,Guzik2015,NavahNadarajah2020}. For steady-state problems, an inconsistent treatment of curved boundaries may further deteriorate residual convergence and lead to unreliable numerical solutions. In addition, curved-edge meshes have been shown to be a necessary condition for achieving high-order accuracy in Lagrangian schemes~\cite{ChengShu2007,ChengShu2014,ChengShu2008,LiuMorganLieberman2022,CaiWuQiu2025}, which further motivates the development of high-order Eulerian frameworks on fixed curved-edge meshes. Finite volume methods are well suited for this purpose, as they naturally accommodate curved-edge integration and boundary treatments while preserving conservation~\cite{Godunov1959,LeVeque2002,Toro2009}. Among various reconstruction strategies, weighted essentially non-oscillatory (WENO) schemes achieve high-order accuracy in smooth regions through nonlinear weighting mechanisms while effectively suppressing spurious oscillations near discontinuities~\cite{Shu2009}. {By incorporating derivative or moment information in addition to cell averages, HWENO schemes achieve high-order accuracy on more compact stencils than WENO schemes~\cite{QiuShu2004,QiuShu2005}.Moreover, HWENO schemes can achieve higher computational efficiency with smaller numerical errors and higher resolution~\cite{FanQiuZhao2025,ZhaoQiu2025}.}

{For high-order reconstruction methods that rely on extended spatial stencils, such as WENO and HWENO schemes, extending them to curved-edge meshes introduces notable challenges, particularly regarding boundary treatment and geometric fidelity. It is worth noting that by incorporating auxiliary degrees of freedom (such as derivatives or moments), HWENO schemes achieve a much more compact stencil, which substantially alleviates the stencil-expansion overhead and topological complexity encountered by standard WENO methods. Nonetheless, near physical boundaries, multi-cell stencils may still extend beyond the computational domain, requiring specialized high-order boundary treatments. Moreover, the geometric mapping, local metric terms, and numerical quadratures (both volume and surface) on curved cells directly affect the evolution of cell averages and, in moment-based HWENO schemes, the additional moments. If these geometric ingredients are not discretized consistently with the high-order reconstruction, the designed order of accuracy may be degraded\cite{Colella2011,Guzik2015,Kopriva2006}. These difficulties are particularly pronounced near curved solid-wall boundaries, where constructing suitable reconstruction stencils must be coupled with an accurate representation of the boundary geometry and local wall normals to preserve both high-order accuracy and steady-state residual convergence\cite{KrivodonovaBerger2006,Semplice2023}.}

For high-order boundary treatments in complex geometries, several approaches have been developed. One commonly used approach is to construct exterior states through the inverse Lax--Wendroff (ILW) procedure, which imposes high-order numerical boundary conditions by repeatedly using the governing equations and boundary conditions to determine directional derivatives at the boundary~\cite{TanShu2010,Liu2024,ZhuJiangZhang2025,ZhuJiangZhaoZhang2026}. However, the derivation of high-order directional derivatives is extremely complicated, especially for multidimensional nonlinear systems~\cite{TanShu2010,ZhuJiangZhaoZhang2026}. Another class of approaches employs coordinate transformations to map the physical domain onto a regular computational domain~\cite{Colella2011,Kopriva2006}. Such approaches can retain the stencil structure of uniform grids, but require the existence of a nonsingular mapping and careful discretization of metric terms to satisfy the geometric conservation laws~\cite{Guzik2015,Ma2024,Kopriva2006}. For geometrically complex domains, constructing a suitable global mapping is often difficult~\cite{Thompson1985,HandbookGrid1999,Cai2021,ThompsonWeatherill1992}. A further alternative is the Cartesian cut-cell (embedded-boundary) approach, which represents complex geometries by intersecting a fixed background grid with the physical boundary, thereby simplifying mesh generation. High-order finite-volume and DG/FV cut-cell methods have been used for flows over immersed bodies, incorporating small-cell treatments, high-order geometric integration, and shock-capturing techniques~\cite{MuralidharanMenon2016,GulizziAlmgrenBell2022,CaiWuQiu2025}. In general, the accuracy and stability of cut-cell methods depend on accurate geometric integration and require appropriate treatment of cells with small volume fractions.

For reflective solid-wall boundaries, ghost cells are typically constructed outside the wall, and a Riemann problem is solved using a symmetrically reflected state. This approach is effective for straight walls, but may produce large errors in curved geometries because the computational boundary normal is inconsistent with the true physical wall normal, a difficulty recognized as early as the late 1960s by Moretti~\cite{Moretti1969}. Later, Rizzi and Dadone incorporated curvature information into solid-wall boundary conditions by using the physical wall normal and pressure extrapolation~\cite{Rizzi1978,Dadone1998}. For high-order methods, this issue becomes even more delicate. Bassi and Rebay~\cite{BassiRebay1997} showed that if a curved boundary is still approximated by a low-order or straight-sided representation, the geometric error may limit the convergence accuracy of the high-order scheme. Krivodonova and Berger~\cite{KrivodonovaBerger2006} further emphasized that incorporating a curved-boundary representation together with a compatible solid-wall treatment can improve the accuracy of high-order schemes. Recently, Zhang, Ji and Xu~\cite{ZhangJiXu2026} proposed a one-sided third-order boundary treatment for high-order compact gas-kinetic schemes, showing that the wall boundary closure should be consistent with both the numerical formulation and the boundary geometry.

Based on these observations, we develop a boundary treatment for finite volume HWENO schemes on curved-boundary meshes, which is consistent with both the curved-cell geometry and the local reflective boundary condition. The main contributions are as follows:
\begin{enumerate}
	\item A fifth-order HWENO reconstruction framework is developed for curved-edge cells, with zeroth- and first-order moments defined and evolved directly on the physical mesh.
	\item A boundary treatment is developed for curved reflective solid walls that preserves fifth-order accuracy near curved boundaries and improves the residual convergence for steady-state problems.
	\item The compatibility between the numerical-flux dissipation and the curved reflective boundary treatment is analyzed. A perturbation analysis shows that approximate Riemann solvers that resolve only the acoustic waves (Lax--Friedrichs, HLL) introduce excessive dissipation near reflective walls, leading to a degradation of the convergence order; whereas solvers that individually resolve the contact wave (Roe, HLLC) preserve the designed fifth-order accuracy.
\end{enumerate}
This paper is organized as follows. Section~\ref{sec2} presents the fifth-order finite-volume HWENO scheme on two-dimensional curved-edge meshes and analyzes the effect of numerical-flux dissipation near curved reflective boundaries. Section~\ref{sec3} introduces the treatment of curved reflective boundaries. Section~\ref{sec4} presents numerical experiments to assess accuracy, robustness, shock-capturing capability, and steady-state convergence. Section~\ref{sec5} concludes the paper.

\section{Description of the HWENO scheme on curved-edge meshes}
\label{sec2}
\setcounter{equation}{0}
\setcounter{figure}{0}
\setcounter{table}{0}

{In this section, we present the fifth-order finite-volume HWENO scheme on curved-edge meshes. First we derive the semi-discrete evolution equations for cell averages and first-order moments and describe the evaluation of cell and edge integrals using local geometric mappings and Gaussian quadrature. Then we introduce the numerical fluxes and analyze the effect of their dissipation on the accuracy of boundary cells near curved reflective walls. Finally, we present the moment-based HWENO reconstruction, and describe the third-order SSP Runge--Kutta time discretization incorporating first-order moment corrections.}

\subsection{Semi-discrete HWENO scheme}

We consider two-dimensional (2D) scalar hyperbolic conservation laws
\begin{equation}
\label{EQ} \left\{
\begin{array}
{ll}
u_t+ f_x(u)+ g_y(u)=0, \\
u(x,y,0)=u_0(x,y). \\
\end{array}
\right.
\end{equation}
which is defined over a given domain $\Omega$. We assume that the domain $\Omega$ is partitioned into $\left \{ I_{i} \right \},i=1,2,...,N$. 

Then we select the test function for the unstructured mesh. The test function is chosen as $\varphi(x,y) \in \left\{ 1, \frac{x - x_{i}}{\sqrt{A_{i}}}, \frac{y - y_{i}}{\sqrt{A_{i}}} \right\}$, where $(x_{i}, y_{i})$ denotes the centroid of the cell $I_{i}$. These functions satisfy the conditions $\int_{I_{i}} (x - x_{i}) \, dV = 0$ and $\int_{I_{i}} (y - y_{i}) \, dV = 0$, with $A_{i}$ representing the area of cell $I_{i}$. We then multiply equation (\ref{EQ}) by the test function $\varphi(x,y)$ and perform integration over the cell $I_{i}$, we have

\begin{equation}
\label{BLS} \left\{
\begin{array}
{ll}
\frac{\mathrm{d} \bar{u  }_{i}(t) }{\mathrm{d} t} =-\frac{1}{A_{i} } \int_{\partial I _{i} }^{}\mathbf{F} \cdot \mathbf{n} ds , \\\\
\frac{\mathrm{d} \bar{v  }_{i}(t) }{\mathrm{d} t} =-\frac{1}{A_{i} } \int_{\partial I _{i} }^{}\frac{x-x_{i} }{\sqrt{A_{i} } } \mathbf{F} \cdot \mathbf{n} ds+\frac{1}{A_{i}^{\frac{3}{2} } } \int_{I_{i} }^{} fdV , \\\\  
\frac{\mathrm{d} \bar{w  }_{i}(t) }{\mathrm{d} t} =-\frac{1}{A_{i} } \int_{\partial I _{i} }^{}\frac{y-y_{i} }{\sqrt{A_{i} } } \mathbf{F} \cdot \mathbf{n} ds+\frac{1}{A_{i}^{\frac{3}{2} } } \int_{I_{i} }^{} gdV,
\end{array}
\right.
\end{equation}
where $\bar{u}_{i}(t) =\frac{1}{A_{i} } \int_{I _{i} }u(x,y,t)dV$, $\bar{v}_{i}(t)=\frac{1}{A_{i}}\int_{I_{i}}u(x,y,t)\frac{x-x_{i}}{\sqrt{A_{i}}}dV$
, and $\bar{w}_{i}(t) =\frac{1}{A_{i} } \int_{I_{i}} u(x,y,t)\frac{y-y_{i}}{\sqrt{A_{i} } } dV $ denote the zeroth-order moment, the first-order moment in the x-direction and the first-order moment in the y-direction, respectively. $\mathbf{F} =(f,g)$, $\mathbf{n}$ denotes the outward unit normal to the boundary of cell $I_{i}$.

\subsection{Treatment of cell Integrals and edge Integrals on Curved-Edge Meshes}

\begin{figure}
	\centering
	\includegraphics[width=0.5\textwidth]{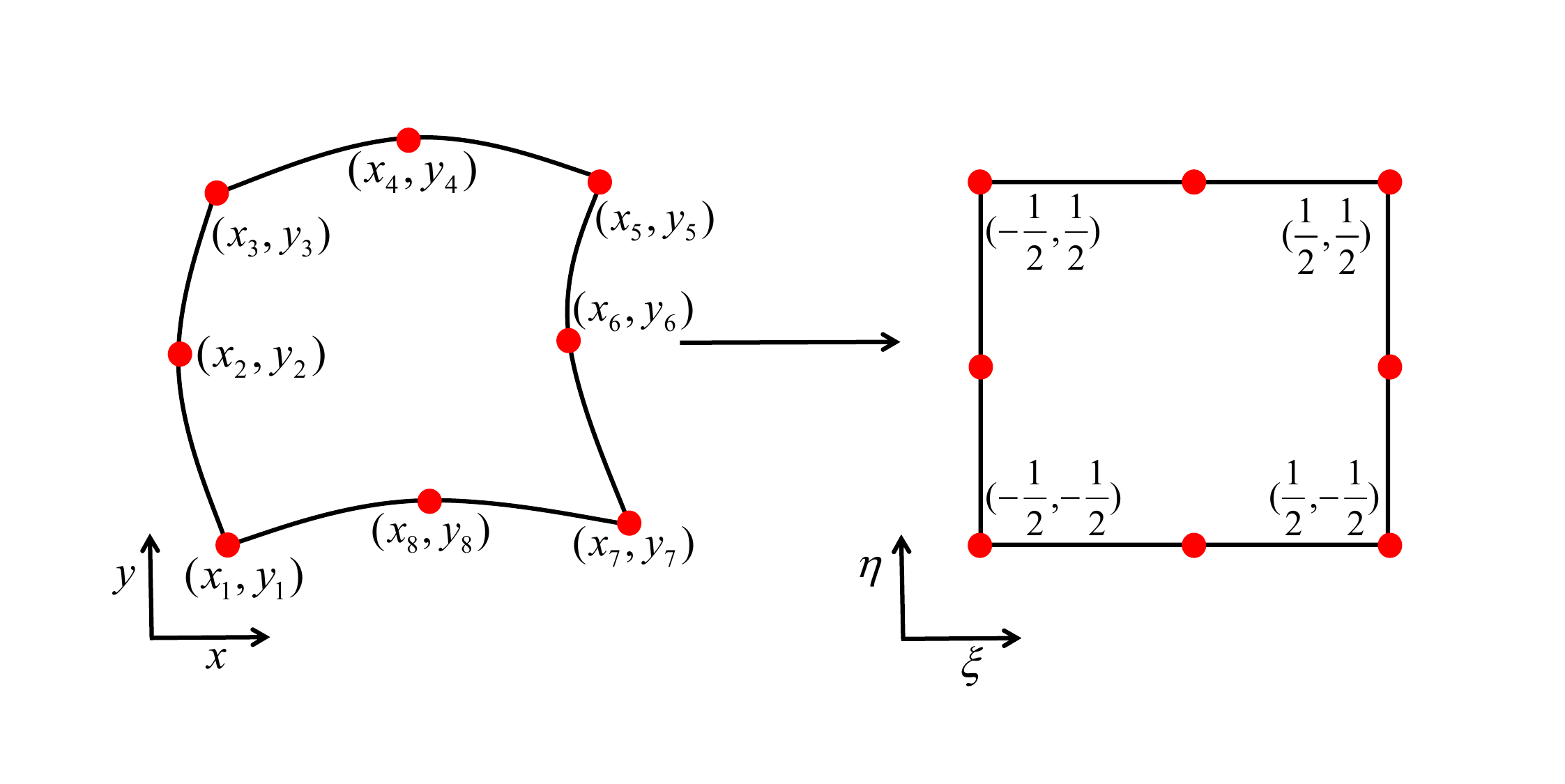}
	\caption{Mapping from a curved quadrilateral with quadratically-curved edges to a canonical square.}
	\label{qu}
\end{figure}

In the process of evaluating Eq.~\eqref{BLS}, both cell integrals and edge integrals over the curved cell edges need to be computed. To facilitate the numerical evaluation of the cell and edge integrals on curved-edge meshes, each curved quadrilateral cell $I_i$ in the physical $x$-$y$ plane is mapped onto a standard square in the computational $\xi$-$\eta$ plane, and the resulting integrals are computed by Gaussian quadrature. The local mappings are introduced only for the numerical integration to determine the physical locations of the quadrature points and the corresponding Jacobian or edge metric factors, while the numerical scheme itself is implemented directly on the physical curved-edge mesh.

Given the four vertices and the midpoints of the curved edges of cell $I_i$,
we introduce a local mapping from the reference square
$[-\frac{1}{2},\frac{1}{2}]^2$ to the physical curved cell:
\begin{equation}
	\label{map}
	\begin{pmatrix}
		x\\
		y
	\end{pmatrix}
	=
	\boldsymbol{\Phi}_{i}(\xi,\eta)
	=
	\begin{pmatrix}
		\displaystyle
		\sum_{m=1}^{8} a_m^S \phi_m(\xi,\eta)\\[2mm]
		\displaystyle
		\sum_{m=1}^{8} b_m^S \phi_m(\xi,\eta)
	\end{pmatrix},
\end{equation}
where the basis functions are
\[
\begin{aligned}
	&\phi_1=1,\qquad \phi_2=\xi,\qquad \phi_3=\eta,\qquad
	\phi_4=\xi\eta,\\
	&\phi_5=\xi^2,\qquad \phi_6=\eta^2,\qquad
	\phi_7=\xi^2\eta,\qquad
	\phi_8=\xi\eta^2.
\end{aligned}
\]

The coefficients \(a_m^S\) and \(b_m^S\) are determined by the coordinates of the four vertices
and the four edge midpoints; their explicit expressions are given in Appendix~\ref{app:cell_mapping}.

Under this mapping, the cell average can be written as
\begin{equation}
	\begin{split}
		\bar{u}_{i}
		&=
		\frac{1}{A_i}
		\int_{I_i} u_i(x,y)\,dV\\
		&=
		\frac{1}{A_i}
		\int_{-\frac{1}{2}}^{\frac{1}{2}}
		\int_{-\frac{1}{2}}^{\frac{1}{2}}
		u_i\bigl(\boldsymbol{\Phi}_{i}(\xi,\eta)\bigr)
		\left|J_i(\xi,\eta)\right|
		\,d\xi d\eta,
	\end{split}
\end{equation}
where
\begin{equation}
	J_i(\xi,\eta)
	=
	\det\left(
	\frac{\partial \boldsymbol{\Phi}_{i}(\xi,\eta)}
	{\partial(\xi,\eta)}
	\right).
\end{equation}

\begin{figure}
	\centering
	\includegraphics[width=0.5\textwidth]{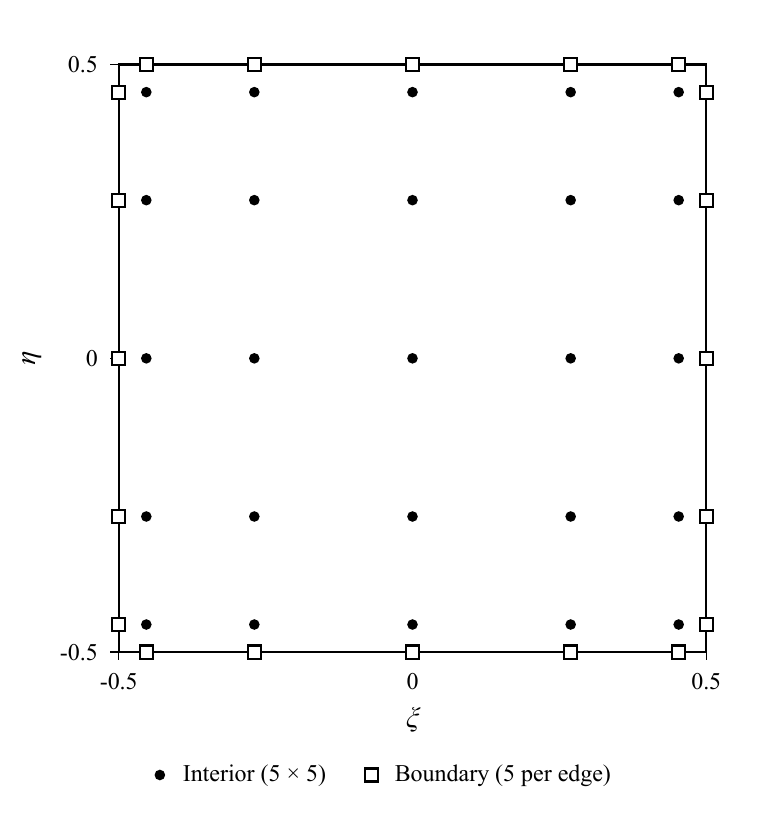}
	\caption{Five-point Gaussian quadrature on a quadratic curved edge and the corresponding reference interval $\left[-\frac{1}{2},\frac{1}{2}\right]$.}
	\label{quadrature}
\end{figure}

The explicit form of \(J_i(\xi,\eta)\) is also listed in Appendix~\ref{app:cell_mapping}.
Since this Jacobian determinant is generally a nonlinear function of \(\xi\) and \(\eta\),
a sufficiently accurate quadrature rule is required to preserve the desired order of accuracy
for the cell integral. In the present work, five Gaussian quadrature points on each cell edge and $5\times5$ tensor-product Gaussian quadrature points in the cell interior are employed to provide the quadrature accuracy required by the fifth-order scheme~\cite{LiuMorganLieberman2022}, with the quadrature points shown in Fig.~\ref{quadrature}.

We have previously described the method for calculating surface integrals. Next, we discuss the procedure for calculating curve integrals. To compute the integral over a curve, we map the quadratic curve onto the interval $\left [ -\frac{1}{2},\frac{1}{2} \right ]$. For example, consider the \(k\)-th edges of a surface cell that pass through the points $\left ( x_{1} , y_{1} \right ), \left ( x_{2} , y_{2} \right ), \left ( x_{3} , y_{3} \right )$. Given the endpoints and midpoints of a quadratic curve edge, its mapping from $\left ( x_{1} , y_{1} \right ), \left ( x_{2} , y_{2} \right ), \left ( x_{3} , y_{3} \right )$ to $\left [ -\frac{1}{2},\frac{1}{2} \right ]$ can be determined using an interpolation function.

\begin{equation}
\label{mapbian} \binom{x}{y} =\mathbf{\Psi} ^k_{i}(\xi)=\binom{a_{1}^L +a_{2}^L \xi +a_{3}^L \xi^{2} }{b_{1}^L +b_{2}^L \xi +b_{3}^L \xi^{2}},
\end{equation}
where
\begin{equation}
\label{EQ2} \left\{
\begin{array}
{ll}
a_{1}^L = x_{2},\\
a_{2}^L = x_{3}-x_{1},\\
a_{3}^L = 2(x_{1}-2x_{2}+x_{3}),\\
b_{1}^L = y_{2},\\
b_{2}^L = y_{3}-y_{1},\\
b_{3}^L = 2(y_{1}-2y_{2}+y_{3}).\\
\end{array}
\right.
\end{equation}

With this mapping, the edge integrals over the curved cell edges can be evaluated in terms of the one-dimensional reference parameter. For example, the boundary integral in Eq.~\eqref{BLS} can be decomposed as
\begin{equation}
	\int_{\partial I_i} \mathbf{F}\cdot \mathbf{n}\, ds
	=
	\sum_{k=1}^{4}
	\int_{-\frac{1}{2}}^{\frac{1}{2}}
	\sigma_i^{k}(\xi)\,
	\mathbf{F}\bigl(\boldsymbol{\Psi}_{i}^{k}(\xi)\bigr)
	\cdot
	\mathbf{n}_i^{k}(\xi)
	\, d\xi .
\end{equation}
with
\begin{equation}
	\sigma_i^{k}(\xi)
	=
	\left\|
	\frac{d\boldsymbol{\Psi}_{i}^{k}(\xi)}{d\xi}
	\right\|
	=
	\left\|
	\begin{pmatrix}
		a_2^L+2a_3^L\xi\\
		b_2^L+2b_3^L\xi
	\end{pmatrix}
	\right\|
	=
	\sqrt{
		\left(a_2^L+2a_3^L\xi\right)^2
		+
		\left(b_2^L+2b_3^L\xi\right)^2
	}.
\end{equation}
The quantity \(\sigma_i^{k}(\xi)\) is the corresponding arc-length scaling factor, or equivalently the edge metric term, which converts the reference line element \(d\xi\) into the physical arc-length element \(ds\).

\begin{figure}
    \centering
    \includegraphics[width=0.5\textwidth]{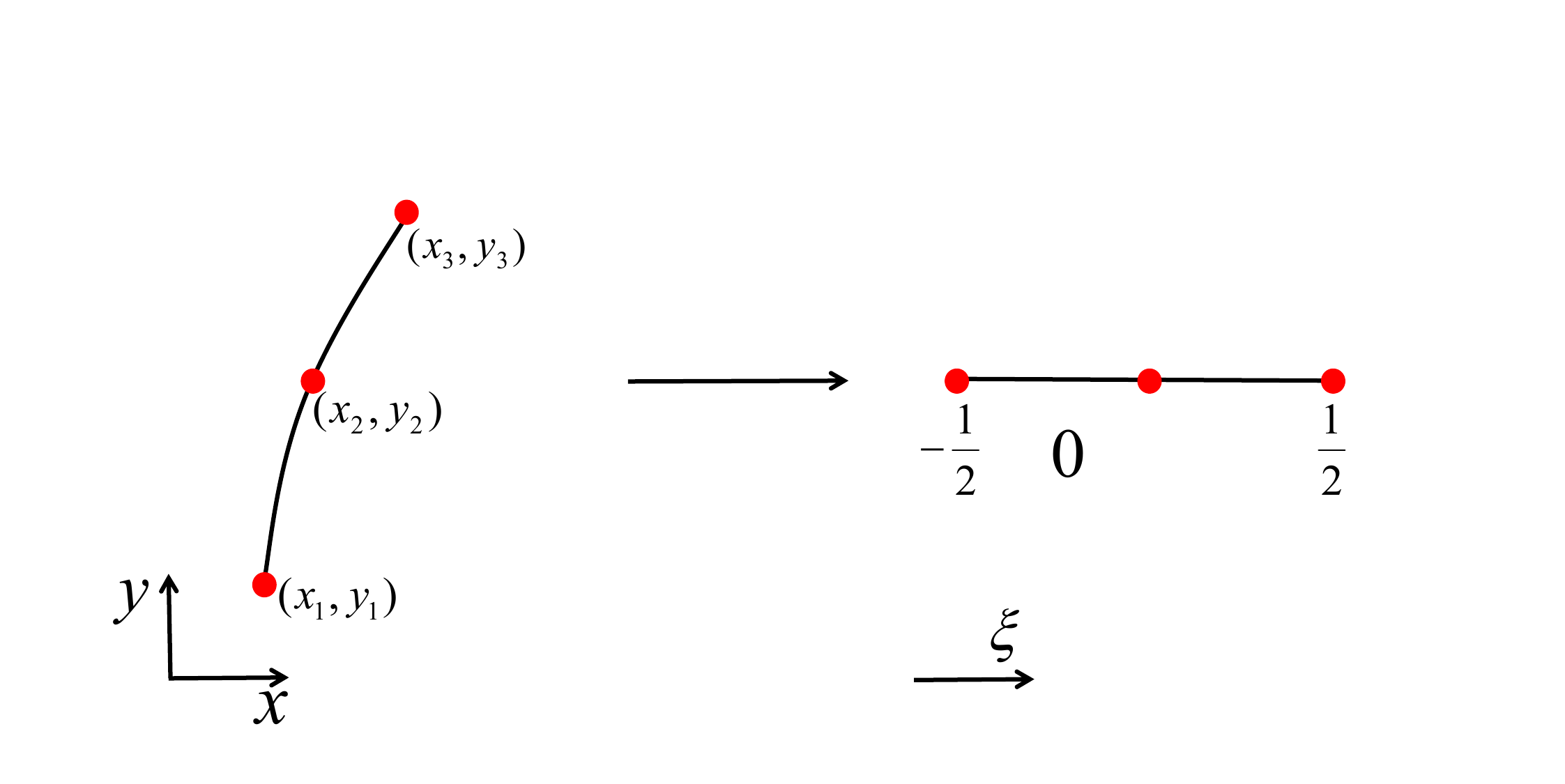}
    \caption{Mapping from quadratic curved edges to $\left [ -\frac{1}{2},\frac{1}{2}  \right ] $.}
    \label{qubian}
\end{figure}

Let $\left \{ \hat{x}_{i}^{k,l }  \right \} _{l =1}^{4}$ and $\left \{ \hat{y}_{i}^{k,l }  \right \} _{l =1}^{4}$ denote the Gaussian quadrature points on the \(k\)-th edge of the cell $I_{i}$,  respectively, and $\left \{ \hat{w}_{i}^{k,l }  \right \} _{l =1}^{4}$ are the weights of Gaussian quadrature rule on the interval $\left [ -\frac{1}{2} ,\frac{1}{2}  \right ] $. In Eq. (\ref{BLS}), we use coordinate transformations and Gaussian quadrature rule to approximate the integral terms over $I_{i}$ and $\partial I_{i}$.

\begin{equation}
\label{jifen} \int_{\partial I _{i} }^{} \mathbf{F} \cdot \mathbf{n}  ds\approx \sum_{k=1}^{4} \sum_{l=1}^{4}\sigma_{i}^{k,l}\hat{w}_l \mathbf{F}(\hat{x} _{i}^{k,l},\hat{y} _{i}^{k,l},t) \cdot \mathbf{n}_{i}^{k,l},
\end{equation}
where $\sigma_{i}^{k,l}$ denotes the arc-length scaling factor on the $l$th Gaussian quadrature point on the \(k\)-th edge of the cell $I_{i}$. And $\mathbf{F}(\hat{x} _{i}^{k,l},\hat{y} _{i}^{k,l},t) \cdot \mathbf{n}_{i}^{k,l}$,$l,k=1,2,3,4$  are reformulated by numerical fluxes in the normal direction $\mathbf{n}$. This will be described in detail in the next section.

\noindent\textbf{Remark 1.}\quad
The local mapping described above is introduced for general quadratic curved-edge quadrilateral cells. The proposed framework is not restricted to this particular mapping. For cells with other geometric structures, such as annular-sector cells obtained by partitioning an annular domain in the radial and angular directions, the same numerical procedure can be applied by introducing an appropriate cellwise local mapping and the corresponding edge parameterizations.

\subsection{Numerical fluxes}

In the following, we will describe the implementation of the different
numerical fluxes adopted for different equations on curvilinear meshes.

\subsubsection{The Lax--Friedrichs flux}

For scalar equation, we employ the Lax--Friedrichs flux described
in~\cite{ZhaoQiu2025}. The Lax--Friedrichs flux is given by
\begin{equation}
	\begin{aligned}
		\mathbf{F}\!\left(
		\hat{x}_{i}^{k,l},
		\hat{y}_{i}^{k,l},
		t
		\right)\cdot\mathbf{n}_{i}^{k,l}
		\approx \frac{1}{2}\Bigg[
		&\left(
		\mathbf{F}\!\left(
		u^{+}\!\left(
		\hat{x}_{i}^{k,l},
		\hat{y}_{i}^{k,l},
		t
		\right)
		\right)
		+
		\mathbf{F}\!\left(
		u^{-}\!\left(
		\hat{x}_{i}^{k,l},
		\hat{y}_{i}^{k,l},
		t
		\right)
		\right)
		\right)\cdot\mathbf{n}_{i}^{k,l}
		\\
		&-\alpha
		\left(
		u^{+}\!\left(
		\hat{x}_{i}^{k,l},
		\hat{y}_{i}^{k,l},
		t
		\right)
		-
		u^{-}\!\left(
		\hat{x}_{i}^{k,l},
		\hat{y}_{i}^{k,l},
		t
		\right)
		\right)
		\Bigg],
		\qquad l,k=1,2,3,4.
	\end{aligned}
\end{equation}
where $\alpha$ is taken as an upper bound for the eigenvalues of the
Jacobian in the $\mathbf{n}_{i}^{k,l}$ direction,
\[
\alpha
=
\max_{l}
\left|
(\alpha_f,\alpha_g)\cdot\mathbf{n}_{i}^{k,l}
\right|,
\]
with
\[
\alpha_f=\max|f'(u)|,
\qquad
\alpha_g=\max|g'(u)|.
\]

\subsubsection{The HLLC flux}

For the Euler equations, we employ the HLLC flux described
in~\cite{Toro2009}, which is given by
\begin{equation}
	\widehat{\mathbf{F}}^{\mathrm{HLLC}}
	\left(
	\mathbf{U}_{L},
	\mathbf{U}_{R};
	\mathbf{n}
	\right)
	=
	\begin{cases}
		\mathbf{F}_{n,L},
		& 0\leq S_{L},
		\\[1mm]
		\mathbf{F}_{n,L}^{*},
		& S_{L}\leq 0\leq S_{*},
		\\[1mm]
		\mathbf{F}_{n,R}^{*},
		& S_{*}\leq 0\leq S_{R},
		\\[1mm]
		\mathbf{F}_{n,R},
		& S_{R}\leq 0,
	\end{cases}
	\label{eq:HLLC_flux}
\end{equation}
where
\begin{equation}
	\mathbf{F}_{n,K}
	=
	\mathbf{F}_{n}(\mathbf{U}_{K}),
	\qquad
	\mathbf{F}_{n,K}^{*}
	=
	\mathbf{F}_{n,K}
	+
	S_{K}
	\left(
	\mathbf{U}_{K}^{*}-\mathbf{U}_{K}
	\right),
	\qquad K=L,R.
	\label{eq:HLLC_star_flux}
\end{equation}

Let
\begin{equation}
	\mathbf{U}
	=
	\left(
	\rho,\rho u,\rho v,E
	\right)^{T}
\end{equation}
be the conservative variables of the two-dimensional Euler equations.
The pressure and sound speed are given by
\begin{equation}
	p
	=
	(\gamma-1)
	\left[
	E-\frac{1}{2}\rho\left(u^{2}+v^{2}\right)
	\right],
	\qquad
	c
	=
	\sqrt{\frac{\gamma p}{\rho}}.
	\label{eq:pressure_sound_speed}
\end{equation}

At a Gaussian quadrature point on a cell edge, the interior and
exterior states are denoted by
\begin{equation}
	\mathbf{U}_{L}=\mathbf{U}^{-},
	\qquad
	\mathbf{U}_{R}=\mathbf{U}^{+},
\end{equation}
respectively. Let
\begin{equation}
	\mathbf{n}
	=
	\left(
	n_{1},n_{2}
	\right)^{T},
	\qquad
	n_{1}^{2}+n_{2}^{2}=1,
\end{equation}
be the outward unit normal vector. The corresponding normal velocities
are defined as
\begin{equation}
	\mu_{K}
	=
	u_{K}n_{1}+v_{K}n_{2},
	\qquad K=L,R.
	\label{eq:normal_velocity}
\end{equation}

The physical flux in the normal direction is
\begin{equation}
	\begin{aligned}
		\mathbf{F}_{n}(\mathbf{U})
		&=
		\mathbf{F}(\mathbf{U})n_{1}
		+
		\mathbf{G}(\mathbf{U})n_{2}
		\\
		&=
		\begin{pmatrix}
			\rho\mu
			\\
			\rho u\mu+pn_{1}
			\\
			\rho v\mu+pn_{2}
			\\
			(E+p)\mu
		\end{pmatrix},
		\qquad
		\mu=un_{1}+vn_{2}.
	\end{aligned}
	\label{eq:normal_physical_flux}
\end{equation}

The left- and right-going wave speeds are estimated by
\begin{equation}
	S_{L}
	=
	\mu_{L}-c_{L}\,\mathrm{coef}_{L},
	\qquad
	S_{R}
	=
	\mu_{R}+c_{R}\,\mathrm{coef}_{R},
	\label{eq:HLLC_left_right_speed}
\end{equation}
where
\begin{equation}
	\mathrm{coef}_{K}
	=
	\begin{cases}
		1,
		& p^{*}\leq p_{K},
		\\[2mm]
		\displaystyle
		\sqrt{
			1+
			\frac{\gamma+1}{2\gamma}
			\left(
			\frac{p^{*}}{p_{K}}-1
			\right)
		},
		& p^{*}>p_{K},
	\end{cases}
	\qquad K=L,R.
	\label{eq:HLLC_coef}
\end{equation}
Here, $\gamma$ denotes the ratio of specific heats. The pressure
estimate and the contact-wave speed are defined as
\begin{equation}
	p^{*}
	=
	\frac{1}{2}
	\left[
	p_{L}+p_{R}
	+
	\left(
	\mu_{L}-\mu_{R}
	\right)c^{*}\rho^{*}
	\right],
	\label{eq:HLLC_pressure_estimate}
\end{equation}
and
\begin{equation}
	S_{*}
	=
	\frac{1}{2}
	\left[
	\mu_{L}+\mu_{R}
	+
	\frac{p_{L}-p_{R}}{c^{*}\rho^{*}}
	\right],
	\label{eq:HLLC_contact_speed}
\end{equation}
where
\begin{equation}
	\rho^{*}
	=
	\frac{\rho_{L}+\rho_{R}}{2},
	\qquad
	c^{*}
	=
	\frac{c_{L}+c_{R}}{2}.
	\label{eq:HLLC_average_values}
\end{equation}

For $K=L,R$, the intermediate conservative state is given by
\begin{equation}
	\mathbf{U}_{K}^{*}
	=
	\rho_{K}
	\frac{S_{K}-\mu_{K}}{S_{K}-S_{*}}
	\begin{pmatrix}
		1
		\\[1mm]
		u_{K}+\left(S_{*}-\mu_{K}\right)n_{1}
		\\[1mm]
		v_{K}+\left(S_{*}-\mu_{K}\right)n_{2}
		\\[2mm]
		\displaystyle
		\frac{E_{K}}{\rho_{K}}
		+
		\left(S_{*}-\mu_{K}\right)
		\left[
		S_{*}
		+
		\frac{p_{K}}
		{\rho_{K}\left(S_{K}-\mu_{K}\right)}
		\right]
	\end{pmatrix}.
	\label{eq:HLLC_star_state}
\end{equation}

We remark that for the Euler equations, the HLLC flux is adopted
instead of the Lax--Friedrichs flux throughout this paper. The reason
is as follows. When computing Example~4.9, we observe that the LF flux
suffers from order reduction near curved reflective boundaries. In fact,
Hindenlang and Gassner~\cite{HindenlangGassner2020} have observed a
similar phenomenon in low Mach number regimes where $|\mu|\ll c$: the
Roe and HLLC fluxes achieve the full designed order of accuracy, whereas
the HLL and LF fluxes suffer from order reduction. The underlying reason
is related to the dissipation structure of the approximate Riemann
solver. The LF and HLL solvers consider only two waves with maximum
velocity $\sim(|\mu|+c)$ and do not resolve the contact wave with
velocity $|\mu|$. Consequently, the dissipation applied to the contact
wave is proportional to $(|\mu|+c)$ rather than $|\mu|$. In low Mach
number flows where $c\gg|\mu|$, this leads to over-upwinding, i.e., the
contact and shear modes receive an excessively large dissipation of
$O(c)$. In contrast, the HLLC and Roe solvers resolve the contact wave
individually and adjust the dissipation accordingly, thereby avoiding
the over-upwinding by construction. In the following, we carry out a
perturbation analysis to quantify this effect near curved reflective
boundaries.

\subsection{Numerical-Flux Dissipation and Boundary-Element Accuracy Analysis}

For reflective boundary problems, the normal velocity at the wall
satisfies $\mu=0$, which is precisely the regime $|\mu|\ll c$. The
details of the curved reflective boundary treatment are presented in
Section~\ref{sec3.2}, here we focus solely on the effect of different
numerical fluxes on the convergence order.

Consider a general numerical flux
$\widehat{\mathbf F}(\mathbf U_L,\mathbf U_R)$.
Expand $\mathbf U_L$ and $\mathbf U_R$ at
$\overline{\mathbf U}$, we obtain
\begin{equation}\label{eq:flux_expand}
	\begin{aligned}
		\widehat{\mathbf F}
		(\mathbf U_L,\mathbf U_R)
		&=
		\widehat{\mathbf F}
		(\overline{\mathbf U},\overline{\mathbf U})
		+
		\frac{1}{2}A_n
		\left(
		\delta\mathbf U_L+\delta\mathbf U_R
		\right)
		+
		\frac{1}{2}D_{\hat F}
		\left(
		\mathbf U_L-\mathbf U_R
		\right)
		+
		O(\|\delta\mathbf U\|^2)
		\\
		&=
		\mathbf F_{n}(\overline{\mathbf U})
		+
		\frac{1}{2}A_n
		\left(
		\delta\mathbf U_L+\delta\mathbf U_R
		\right)
		+
		\frac{1}{2}D_{\hat F}
		\left(
		\mathbf U_L-\mathbf U_R
		\right)
		+
		O(\|\delta\mathbf U\|^2),
	\end{aligned}
\end{equation}
where
\[
\mathbf U_L
=
\overline{\mathbf U}
+
\delta\mathbf U_L,
\qquad
\mathbf U_R
=
\overline{\mathbf U}
+
\delta\mathbf U_R,
\qquad
\|\delta\mathbf U\|^2=\|\delta\mathbf U_L\|^2+\|\delta\mathbf U_R\|^2
\]
$A_n=\partial\mathbf F_n/\partial\mathbf U$ is the flux Jacobian,
$D_{\hat F}=\tilde F_L-\tilde F_R$ is the dissipation operator, and
\begin{equation}\label{eq:diss_op}
	\tilde F_L
	=
	\left.
	\frac{\partial\widehat{\mathbf F}}
	{\partial\mathbf U_L}
	\right|_{\overline{\mathbf U}},
	\qquad
	\tilde F_R
	=
	\left.
	\frac{\partial\widehat{\mathbf F}}
	{\partial\mathbf U_R}
	\right|_{\overline{\mathbf U}}.
\end{equation}

In \eqref{eq:flux_expand}, the term
\[
\mathbf F_n(\overline{\mathbf U})
+
\frac{1}{2}A_n
\left(
\delta\mathbf U_L+\delta\mathbf U_R
\right)
\]
represents the physical flux contribution, while
\[
\frac{1}{2}D_{\hat F}
\left(
\mathbf U_L-\mathbf U_R
\right)
\]
is the dissipation contribution. Denoting
\[
\Delta\mathbf U
=
\mathbf U_R-\mathbf U_L,
\]
the dissipation flux can be written as
\begin{equation}\label{eq:Fdiss}
	\mathbf F_{\mathrm{diss}}
	=
	\frac{1}{2}D_{\hat F}
	\left(
	\mathbf U_L-\mathbf U_R
	\right)
	=
	-\frac{1}{2}D_{\hat F}\Delta\mathbf U.
\end{equation}

For a given interface jump $\Delta\mathbf U$, it can be decomposed as
\begin{equation}\label{eq:jump_decompose}
	\Delta\mathbf U
	=
	P_{-}\Delta\mathbf U
	+
	P_{ld}\Delta\mathbf U
	+
	P_{+}\Delta\mathbf U,
\end{equation}
where $P_{-}$ and $P_{+}$ are the projections onto the left- and
right-going acoustic waves, respectively, and $P_{ld}$ is the
projection onto the contact and shear modes. We therefore focus on the
dissipation acting on the contact/shear component,
\begin{equation}\label{eq:Fdiss_ld}
	\mathbf F_{\mathrm{diss},ld}
	=
	-\frac{1}{2}
	D_{\hat F}
	P_{ld}
	\Delta\mathbf U.
\end{equation}

We first establish a general estimate that applies to any numerical
flux. Let $\mu$ denote the normal velocity at the first interior surface. Since we employ a fifth-order HWENO reconstruction, there exists a
constant $C>0$ such that
\begin{equation}\label{eq:normal_velocity_scale}
\left|\mu_L-\mu\right|+
\left|\mu_R-\mu\right|
\leq Ch^5.
\end{equation}
hence
\begin{equation}\label{eq:local_normal_velocity_scale}
|\mu_L|+|\mu_R|
\leq 2|\mu|+O(h^5).
\end{equation}

For a general numerical flux, define the projected dissipation operator
by
\begin{equation}\label{eq:general_dissipation_operator}
\mathcal D_{\hat F}(\mu_L,\mu_R)
:=
D_{\hat F}(\mu_L,\mu_R)P_{ld}.
\end{equation}
Assume that $\mathcal D_{\hat F}$ is locally Lipschitz continuous with
respect to $(\mu_L,\mu_R)$ in a neighborhood of $(0,0)$. Then there
exists a constant $C_1>0$ such that
\begin{equation}\label{eq:general_lipschitz_estimate}
\left\|
\mathcal D_{\hat F}(\mu_L,\mu_R)
-
\mathcal D_{\hat F}(0,0)
\right\|
\leq
C_1\left(|\mu_L|+|\mu_R|\right)
\end{equation}
for sufficiently small $|\mu_L|+|\mu_R|$. Consequently,
\begin{equation}\label{eq:general_flux_ld_estimate}
\left\|
D_{\hat F}(\mu_L,\mu_R)P_{ld}
\right\|
\leq
\left\|
D_{\hat F}(0,0)P_{ld}
\right\|
+C_1\left(|\mu_L|+|\mu_R|\right).
\end{equation}
This estimate applies to any numerical flux whose projected dissipation
operator is locally Lipschitz continuous. In particular, it does not
require $D_{\hat F}(0,0)P_{ld}=0$.

The value of the zeroth-order term depends on the choice of numerical
flux. The detailed analyses are given in Appendix~\ref{app:contact_shear_dissipation}. In particular,
\begin{equation}\label{eq:zero_velocity_flux_summary}
	\begin{aligned}
		&\left\|
		D_{\hat F}^{\mathrm{LF}}(0,0)P_{ld}
		\right\|
		=O(c),
		\qquad
		\left\|
		D_{\hat F}^{\mathrm{HLL}}(0,0)P_{ld}
		\right\|
		=O(c),
		\\
		&D_{\hat F}^{\mathrm{Roe}}(0,0)P_{ld}
		=0,
		\qquad
		D_{\hat F}^{\mathrm{HLLC}}(0,0)P_{ld}
		=0.
	\end{aligned}
\end{equation}
It follows from \eqref{eq:general_flux_ld_estimate} that
\begin{equation}\label{eq:Roe_HLLC_ld_estimate}
\left\|
D_{\hat F}^{\mathrm{Roe}}P_{ld}
\right\|,
\quad
\left\|
D_{\hat F}^{\mathrm{HLLC}}P_{ld}
\right\|
\leq
C_1\left(|\mu_L|+|\mu_R|\right)
=O(|\mu|).
\end{equation}

\begin{figure}
	\centering
	\includegraphics[width=0.5\textwidth]{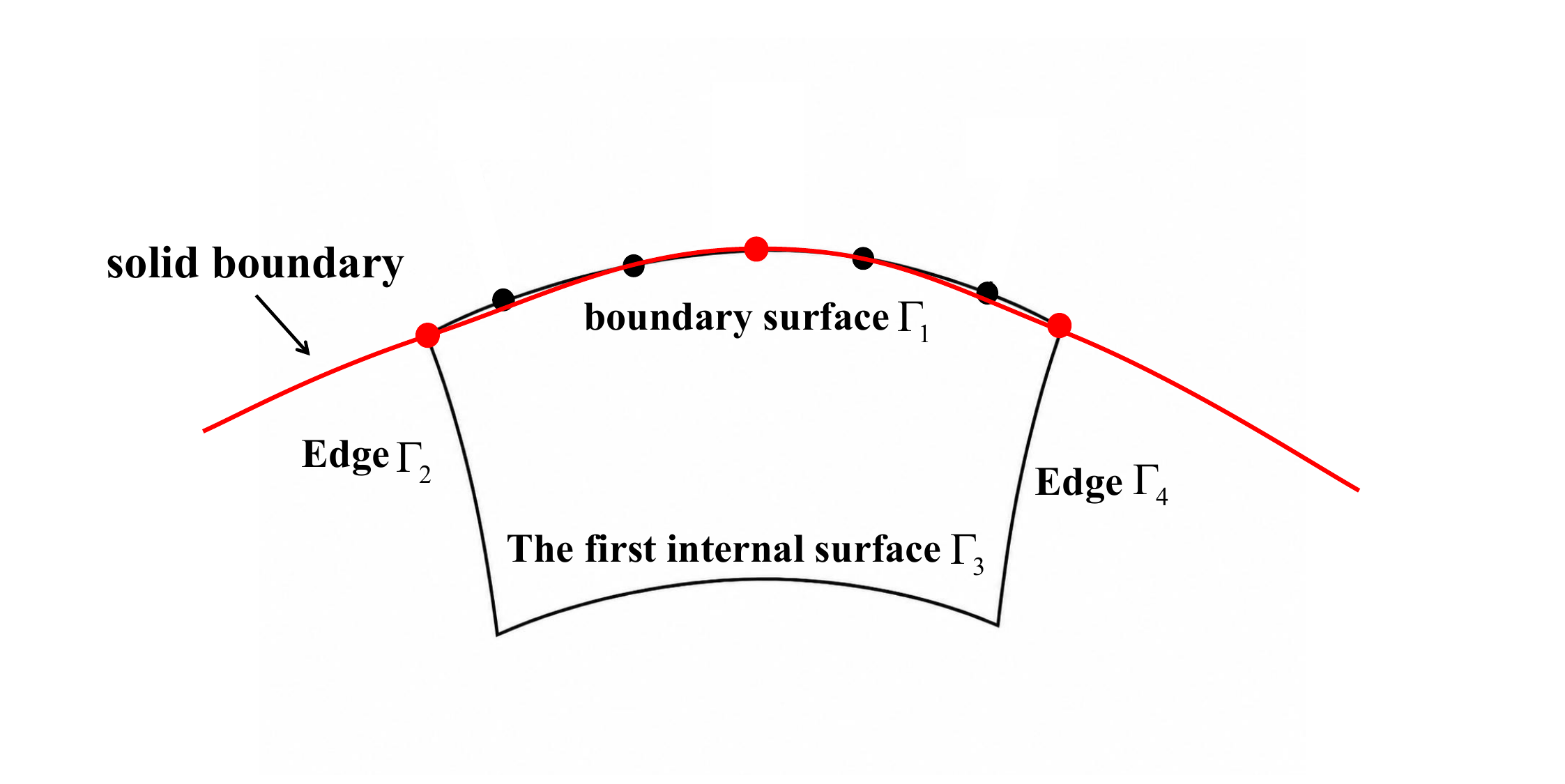}
	\caption{Error analysis of boundary element flux.}
	\label{yangli_flux}
\end{figure}

\subparagraph{{Boundary-element accuracy analysis.}}

We now analyze a boundary element \(K\), distinguishing the boundary
surface \(\Gamma_1\) from the first interior surface \(\Gamma_3\). The
remaining surfaces, \(\Gamma_2\) and \(\Gamma_4\), are the two lateral
surfaces. Recall that the dissipation associated with the
contact/shear modes is given by
\begin{equation}\label{eq:boundary_ld_dissipation}
	\mathbf F_{\mathrm{diss},ld}
	=
	-\frac{1}{2}
	D_{\hat F}P_{ld}\Delta\mathbf U,
	\qquad
	\Delta\mathbf U
	=
	\mathbf U_R-\mathbf U_L.
\end{equation}

\subparagraph{The first interior surface.}

At \(\Gamma_3\), both states are obtained from fifth-order HWENO
reconstruction. Therefore,
\[
\Delta\mathbf U=O(h^5).
\]
For the LF and HLL fluxes, the dissipation acting on the
contact/shear modes satisfies
\[
\left\|
D_{\hat F}^{\mathrm{LF}}P_{ld}
\right\|
=
O(c),
\qquad
\left\|
D_{\hat F}^{\mathrm{HLL}}P_{ld}
\right\|
=
O(c).
\]
Consequently,
\begin{equation}\label{eq:boundary_LF_HLL_diss}
	\mathbf F_{\mathrm{diss},ld}
	=
	-\frac{1}{2}
	D_{\hat F}P_{ld}\Delta\mathbf U
	=
	O(c)\,O(h^5)
	=
	O(h^5).
\end{equation}

For the Roe and HLLC fluxes, the previous analysis gives
\[
\left\|
D_{\hat F}^{\mathrm{Roe}}P_{ld}
\right\|
=
O(|\mu|),
\qquad
\left\|
D_{\hat F}^{\mathrm{HLLC}}P_{ld}
\right\|
=
O(|\mu|).
\]
Since the normal velocity is smooth in the interior, we have
\[
\mu
=
\mu_0+
\left(\partial_n\mu\right)_0h
+
O(h^2).
\]
At the reflective boundary, \(\mu_0=0\), and hence
\[
\mu=O(h).
\]
It follows that
\begin{equation}\label{eq:boundary_Roe_HLLC_diss}
	\mathbf F_{\mathrm{diss},ld}
	=
	O(|\mu|)\,O(h^5)
	=
	O(h^6)
\end{equation}
for both the Roe and HLLC fluxes.

\subparagraph{The boundary surface.}

At the boundary surface \(\Gamma_1\), the reflected states are
\[
\mathbf U^{-}
=
\begin{pmatrix}
	\rho\\
	\rho\mu\\
	\rho u_t\\
	E
\end{pmatrix},
\qquad
\mathbf U^{+}
=
\begin{pmatrix}
	\rho\\
	-\rho\mu\\
	\rho u_t\\
	E
\end{pmatrix}.
\]
Therefore,
\begin{equation}\label{eq:boundary_reflection_jump}
	\Delta\mathbf U
	=
	\mathbf U^{+}-\mathbf U^{-}
	=
	\begin{pmatrix}
		0\\
		-2\rho\mu\\
		0\\
		0
	\end{pmatrix}.
\end{equation}

At the wall, the contact and shear modes are characterized by
continuous pressure and normal velocity. Thus, the jump in
\eqref{eq:boundary_reflection_jump} contains only an acoustic component
and has no projection onto the contact/shear subspace:
\[
P_{ld}\Delta\mathbf U=0.
\]
Consequently,
\begin{equation}\label{eq:boundary_surface_zero_diss}
	\mathbf F_{\mathrm{diss},ld}
	=
	-\frac{1}{2}
	D_{\hat F}P_{ld}\Delta\mathbf U
	=
	0
	\qquad\text{on }\Gamma_1,
\end{equation}
regardless of the choice of numerical flux.

\subparagraph{Contribution to the semi-discrete truncation error.}

For the two-dimensional Euler equations,
\[
\partial_t\mathbf U+\nabla\cdot\mathbf F(\mathbf U)=0.
\]
The exact and semi-discrete finite-volume formulations are, respectively,
\[
\frac{\mathrm d\overline{\mathbf U}_K}{\mathrm dt}
=
-\frac{1}{|K|}
\int_{\partial K}
\mathbf F(\mathbf U)\cdot\mathbf n\,\mathrm ds,
\]
and
\[
\frac{\mathrm d\overline{\mathbf U}_K}{\mathrm dt}
=
-\frac{1}{|K|}
\sum_{m=1}^{4}
\int_{\Gamma_m}
\widehat{\mathbf F}_m\cdot\mathbf n_m\,\mathrm ds.
\]
Writing
\[
\widehat{\mathbf F}
=
\mathbf F_{\mathrm{physical}}
+
\mathbf F_{\mathrm{diss}},
\]
the contribution of the contact/shear dissipation is
\begin{equation}\label{eq:boundary_total_dissipation}
	\mathcal E_{\mathrm{diss},ld}
	=
	\frac{1}{|K|}
	\sum_{m=1}^{4}
	\int_{\Gamma_m}
	\mathbf F_{\mathrm{diss},ld}\cdot\mathbf n_m\,\mathrm ds.
\end{equation}

Because of \eqref{eq:boundary_surface_zero_diss}, the contribution from
\(\Gamma_1\) vanishes. On the first interior surface
\(\Gamma_3\), whose length is \(O(h)\) and for which \(|K|=O(h^2)\),
equations \eqref{eq:boundary_LF_HLL_diss} and
\eqref{eq:boundary_Roe_HLLC_diss} yield
\[
\frac{1}{|K|}
\int_{\Gamma_3}
\mathbf F_{\mathrm{diss},ld}\cdot\mathbf n_3\,\mathrm ds
=
\begin{cases}
	O(h^4), & \text{for LF and HLL},\\[2mm]
	O(h^5), & \text{for Roe and HLLC}.
\end{cases}
\]

It remains to consider the two lateral surfaces \(\Gamma_2\) and
\(\Gamma_4\). Let
\[
\widehat{\mathbf F}_2
=
\mathbf F_2+\mathbf e_2,
\qquad
\widehat{\mathbf F}_4
=
\mathbf F_4+\mathbf e_4,
\]
where the fifth-order reconstruction gives
\[
\mathbf e_2
=
\mathcal C
\left(
x_{i-\frac12,j},y_{i-\frac12,j}
\right)h^5
+
O(h^6),
\]
and
\[
\mathbf e_4
=
\mathcal C
\left(
x_{i+\frac12,j},y_{i+\frac12,j}
\right)h^5
+
O(h^6).
\]
Since the same reconstruction procedure is used on both lateral
surfaces, the leading-order errors are evaluations of the same smooth
function \(\mathcal C(x,y)\). Assuming that \(\mathcal C\) is locally
Lipschitz continuous, we have
\[
\left\|
\mathcal C
\left(
x_{i+\frac12,j},y_{i+\frac12,j}
\right)
-
\mathcal C
\left(
x_{i-\frac12,j},y_{i-\frac12,j}
\right)
\right\|
\leq Ch.
\]
Therefore,
\begin{equation}\label{eq:boundary_lateral_dissipation}
	\frac{1}{|K|}
	\sum_{m=2,4}
	\int_{\Gamma_m}
	\mathbf F_{\mathrm{diss},ld}\cdot\mathbf n_m\,\mathrm ds
	=
	\frac{O(h)\,O(h^5)}{h}
	=
	O(h^5).
\end{equation}

Combining the contributions from all four surfaces, we obtain
\begin{equation}\label{eq:boundary_final_order}
	\mathcal E_{\mathrm{diss},ld}
	=
	\begin{cases}
		O(h^4), & \text{for LF and HLL},\\[2mm]
		O(h^5), & \text{for Roe and HLLC}.
	\end{cases}
\end{equation}

Overall, the numerical dissipation associated with each characteristic
mode should scale with the propagation speed of that mode itself. In
particular, acoustic modes may receive dissipation of acoustic-wave
scale \(O(c)\), whereas contact and shear modes should receive
dissipation proportional to their own propagation speed,
\(O(|\mu|)\). Assigning acoustic-scale dissipation to the
contact/shear modes therefore leads to excessive numerical dissipation
and may cause order reduction near reflective boundaries.

\subsection{HWENO reconstruction}

To achieve highly accurate reconstructions of \( U^{+} \) and \( U^{-} \), we employ a fifth-order moment-based HWENO scheme. Compared to the fifth-order WENO-ZQ scheme, the fifth-order moment-based HWENO approach offers a more compact stencil, utilizing only the information from neighboring cells, making it particularly advantageous for unstructured grids. In the following, we present a fifth-order moment-based finite volume HWENO scheme with unified stencils based on the zeroth- and first-order moments within the cell set \(\left \{ I_1,I_2,I_3,I_4,I_5,I_6,I_7,I_8,I_9 \right \} \).

{\textbf{Step 1}}. Reconstruct a quartic polynomial $p_{0}(x,y)$ and five linear polynomials$\left \{p_{m}(x,y)\right \}_{m=1}^5$.

\begin{figure}
	\centering
	\includegraphics[width=0.5\textwidth]{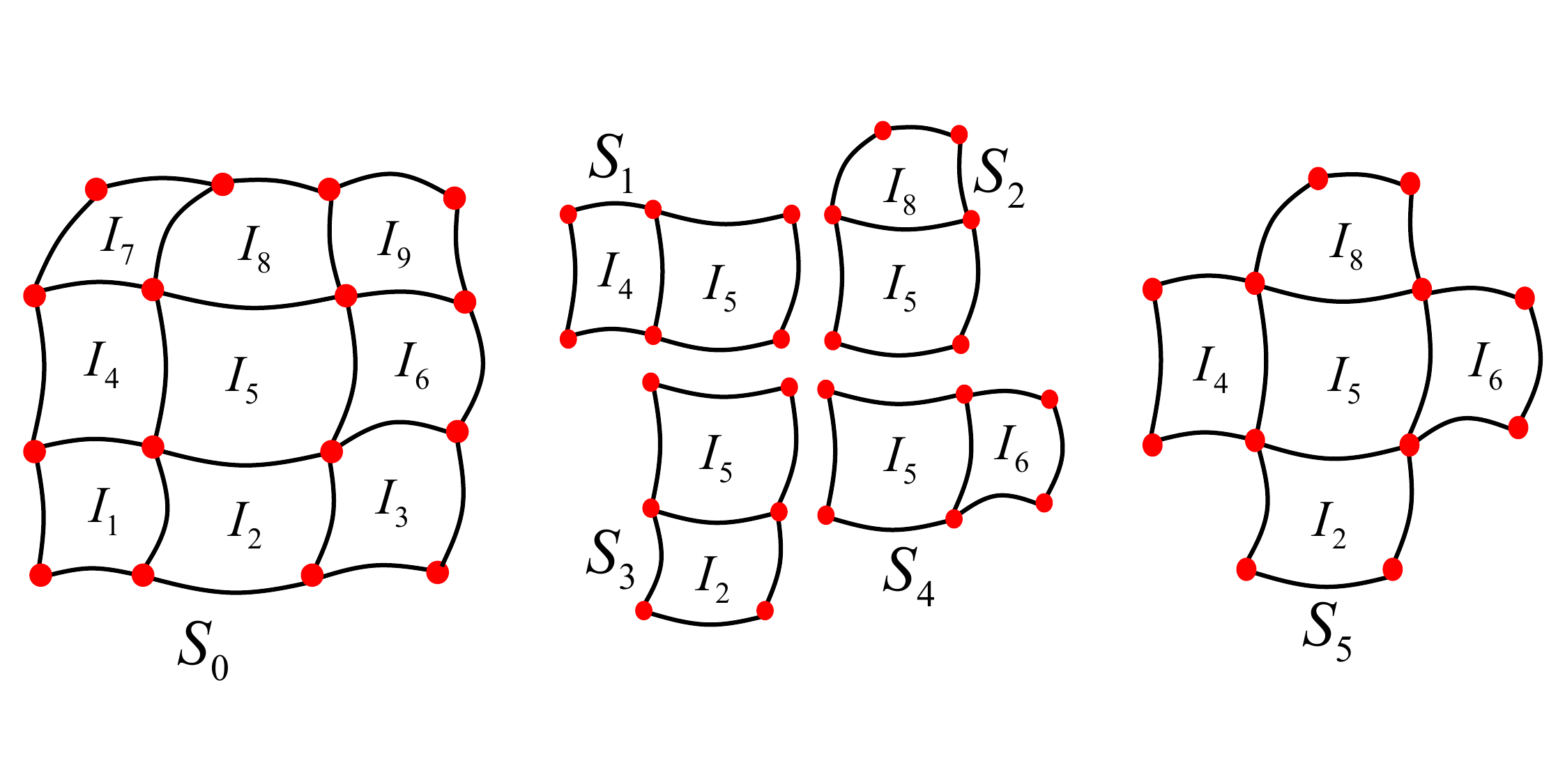}
	\caption{Fifth-order HWENO scheme big stencil $\left \{S_0\right \} $ and five small stencils $\left \{S_1, S_2, S_3, S_4, S_5\right \} $}
	\label{moban}
\end{figure}

Firstly, we consider a big stencil $S_0$ and five small stencils $\left \{S_m \right \}_{m=1,2,3,4,5} $ shown in Fig.\ref{moban}. Here the big stencil $S_0$ contains the values $\left\{\bar{{u}}_5,\bar{{u}}_{k},\bar{{v}}_{k},\bar{{w}}_{k}\right \}_{k=1,2,3,4,6,7,8,9}$ and the small stencils contain the values $\left\{\bar{{u}}_5,\bar{{u}}_{2},\bar{{v}}_{2},\bar{{w}}_{2} \right \}$, $\left\{\bar{{u}}_5,\bar{{u}}_{4},\bar{{v}}_{4},\bar{{w}}_{4} \right \}$, $\left\{\bar{{u}}_5,\bar{{u}}_{6},\bar{{v}}_{6},\bar{{w}}_{6} \right \}$, $\left\{\bar{{u}}_5,\bar{{u}}_{8},\bar{{v}}_{8},\bar{{w}}_{8} \right \}$, $\left\{\bar{{u}}_5,\bar{{u}}_{2},\bar{{u}}_{4},\bar{{u}}_{6},\bar{{u}}_{8} \right \}$
respectively. Then we can interpolate to obtain a quartic polynomial $p_0(x,y)$ based on the big stencil $S_0$, exactly satisfying as follows:

\begin{equation}
	\frac{1}{A_k}
	\int_{I_k}
	p_0(x,y)
	\,dx\,dy
	=
	\bar{u}_k,
	\qquad
	k=1,2,3,4,5,6,7,8,9.
\end{equation}

and perform least square on the following conditions:
\begin{equation}
	\begin{aligned}
		\frac{1}{A_k}
		\int_{I_k}
		p_0(x,y)
		\frac{x-x_k}{\sqrt{A_k}}
		\,dx\,dy
		&=
		\bar{v}_k,
		\qquad
		k=1,2,3,4,6,7,8,9,
		\\[2mm]
		\frac{1}{A_k}
		\int_{I_k}
		p_0(x,y)
		\frac{y-y_k}{\sqrt{A_k}}
		\,dx\,dy
		&=
		\bar{w}_k,
		\qquad
		k=1,2,3,4,6,7,8,9.
	\end{aligned}
\end{equation}
and five linear polynomials $\left \{p_m(x,y)\right \}_{m=1}^5$ are approximated by a least-squares linear interpolation. Here, the conditions marked by $(\ast)$ are satisfied exactly, and the least square is performed for the conditions marked by $(+)$.
\begin{equation}
	\begin{aligned}
		(\ast)\quad &
		\frac{1}{A_{5}}\int_{I_{5}} p_m(x,y)\,dx\,dy
		=\bar{u}_{5},
		&\qquad (+)\quad &
		\frac{1}{A_{k}}\int_{I_{k}} p_m(x,y)\,dx\,dy
		=\bar{u}_{k},
		\\
		(+)\quad &
		\frac{1}{A_{k}}\int_{I_{k}}
		p_m(x,y)\frac{x-x_{k}}{\sqrt{A_{k}}}\,dx\,dy
		=\bar{v}_{k},
		&\qquad (+)\quad &
		\frac{1}{A_{k}}\int_{I_{k}}
		p_m(x,y)\frac{y-y_{k}}{\sqrt{A_{k}}}\,dx\,dy
		=\bar{w}_{k}.
	\end{aligned}
\end{equation}
for $m=1$, $k=2$; $m=2$, $k=4$; $m=3$, $k=6$; $m=4$, $k=8$, and
\begin{equation}
	(\ast)\quad
	\frac{1}{A_5}\int_{I_5}p_5(x,y)\,dx\,dy=\bar{u}_5,
	\qquad
	(+)\quad
	\frac{1}{A_k}\int_{I_k}p_5(x,y)\,dx\,dy=\bar{u}_k,
	\qquad k=2,4,6,8.
\end{equation}

{\textbf{Step 2}}. To compute smoothness indicators for the polynomials \(\left\{ p_m \right\}_{m=0}^5\), the smoothness indicators evaluate the regularity of these polynomials, determining whether a discontinuity is present near the current reconstruction cell. This allows for the selection of a more suitable combination of stencils. The smoothness indicators used in this context are defined as follows~\cite{ZhaoQiu2025}:

\begin{equation}
\beta_{m}=\sum_{|l|=1}^{r} A_{i}^{|l|}\left(\frac{\partial^{|l|}}{\partial x^{l_{1}} \partial y^{l_{2}}} p_{m}\left(x_{i}, y_{i}\right)\right)^{2}, m=0, \cdots, 5,
\end{equation}
where $l=(l_1,l_2)$, $|l|=l_1+l_2$ and $r$ is the degree of $p_m(x,y)$.

{\textbf{Step 3}}. Calculate nonlinear weights based on linear weights and smoothness indicators. To measure the overall difference between the smoothness indicators$\left \{ \beta_m \right \}_{m=0}^5$, we use the parameter $\tau $, is defined as
\begin{equation}
\tau =\left (\frac{|\beta _0-\beta_1|+|\beta _0-\beta_2|+|\beta _0-\beta_3|+|\beta _0-\beta_4|+|\beta _0-\beta_5|}{5} \right ) ^2
\end{equation}

Immediately after that, we compute the nonlinear weights by
\begin{equation}
\omega_m=\frac{\widetilde{\omega}_m}{\sum_{k=0}^{5}\widetilde{\omega}_k} , \widetilde{\omega}_m=\gamma_m\left(1+\frac{\tau}{u_{\text{ave}}^2 \beta_m +u_{\text{ave}}^4 \varepsilon } \right ), m=0,1,2,3,4,5
\end{equation}
where $\gamma_m$ is the linear weight, can be taken as any positive number and is required to satisfy $\sum_{m=0}^5\gamma_m=1$, In practical calculations, we usually take $\gamma_0=0.95,\gamma_1=\gamma_2=\gamma_3=\gamma_4=\gamma_5=0.01$. And $\varepsilon =10^{-8}$ is to avoid zero denominator. Here $u_{\text{ave}}=\frac{\sum_{k=1}^{9}|u_k|}{9}
+10^{-40}$ reference~\cite{ZhaoQiu2025}. This quantity is introduced to normalize the scale of the solution variables, thereby effectively suppressing spurious oscillations.

By combining the quartic polynomial \(p_0\) and the linear polynomials \(\left\{ p_m \right\}_{m=1}^5\) obtained above, along with the linear weights \(\left\{ \gamma_m \right\}_{m=0}^5\) and nonlinear weights \(\left\{\omega_m \right\}_{m=0}^5\), we can construct the reconstruction polynomial \(u_{i}(x,y)\) and derive the higher-order corrected first-order moments \(\hat{v}_{i}\) and \(\hat{w}_{i}\). These are defined as follows:

\begin{equation}
	\label{CG1}
	\left\{
	\begin{aligned}
		&u_i(x,y)
		=
		\omega_0
		\left(
		\frac{1}{\gamma_0}p_0(x,y)
		-
		\sum_{m=1}^{5}
		\frac{\gamma_m}{\gamma_0}p_m(x,y)
		\right)
		+
		\sum_{m=1}^{5}
		\omega_m p_m(x,y),
		\\[2mm]
		&\widehat{v}_i
		=
		\frac{1}{A_i}
		\int_{I_i}
		u_i(x,y)
		\frac{x-x_i}{\sqrt{A_i}}
		\,\mathrm{d}x\,\mathrm{d}y,
		\\[2mm]
		&\widehat{w}_i
		=
		\frac{1}{A_i}
		\int_{I_i}
		u_i(x,y)
		\frac{y-y_i}{\sqrt{A_i}}
		\,\mathrm{d}x\,\mathrm{d}y.
	\end{aligned}
	\right.
\end{equation}

{\textbf{Step 4}}. Time discretizations for the semi-discrete scheme

In order to ensure the stability of the scheme, we have applied corrections to the first-order moments in the time discretizations. The time discretization method used is the third-order strong stability-preserving (SSP) Runge-Kutta (RK) method. At this point, we have established the 2D curve moment-based finite volume HWENO formulation, which is expressed as:
\begin{equation}
	\label{CG}
	\left\{
	\begin{aligned}
		&\begin{bmatrix}
			\bar{u}_i^{(1)}\\
			\bar{v}_i^{(1)}\\
			\bar{w}_i^{(1)}
		\end{bmatrix}
		=
		\begin{bmatrix}
			\bar{u}_i^n\\
			\widehat{v}_i^n\\
			\widehat{w}_i^n
		\end{bmatrix}
		+
		\Delta t
		\begin{bmatrix}
			Lu(\bar{u}^n,\bar{v}^n,\bar{w}^n)\\
			Lv(\bar{u}^n,\bar{v}^n,\bar{w}^n)\\
			Lw(\bar{u}^n,\bar{v}^n,\bar{w}^n)
		\end{bmatrix},
		\\[3mm]
		&\begin{bmatrix}
			\bar{u}_i^{(2)}\\
			\bar{v}_i^{(2)}\\
			\bar{w}_i^{(2)}
		\end{bmatrix}
		=
		\frac{3}{4}
		\begin{bmatrix}
			\bar{u}_i^n\\
			\widehat{v}_i^n\\
			\widehat{w}_i^n
		\end{bmatrix}
		+
		\frac{1}{4}
		\Bigg[
		\begin{bmatrix}
			\bar{u}_i^{(1)}\\
			\widehat{v}_i^{(1)}\\
			\widehat{w}_i^{(1)}
		\end{bmatrix}
		+
		\Delta t
		\begin{bmatrix}
			Lu(\bar{u}^{(1)},\bar{v}^{(1)},\bar{w}^{(1)})\\
			Lv(\bar{u}^{(1)},\bar{v}^{(1)},\bar{w}^{(1)})\\
			Lw(\bar{u}^{(1)},\bar{v}^{(1)},\bar{w}^{(1)})
		\end{bmatrix}
		\Bigg],
		\\[3mm]
		&\begin{bmatrix}
			\bar{u}_i^{n+1}\\
			\bar{v}_i^{n+1}\\
			\bar{w}_i^{n+1}
		\end{bmatrix}
		=
		\frac{1}{3}
		\begin{bmatrix}
			\bar{u}_i^n\\
			\widehat{v}_i^n\\
			\widehat{w}_i^n
		\end{bmatrix}
		+
		\frac{2}{3}
		\Bigg[
		\begin{bmatrix}
			\bar{u}_i^{(2)}\\
			\widehat{v}_i^{(2)}\\
			\widehat{w}_i^{(2)}
		\end{bmatrix}
		+
		\Delta t
		\begin{bmatrix}
			Lu(\bar{u}^{(2)},\bar{v}^{(2)},\bar{w}^{(2)})\\
			Lv(\bar{u}^{(2)},\bar{v}^{(2)},\bar{w}^{(2)})\\
			Lw(\bar{u}^{(2)},\bar{v}^{(2)},\bar{w}^{(2)})
		\end{bmatrix}
		\Bigg].
	\end{aligned}
	\right.
\end{equation}
where \(\hat{v}_{i}^n\), \(\hat{v}_{i}^{(1)}\), and \(\hat{v}_{i}^{(2)}\) denote the high-order corrected values of 
\(\bar{v}_{i}^n\), \(\bar{v}_{i}^{(1)}\), and \(\bar{v}_{i}^{(2)}\), respectively.
Similarly, \(\hat{w}_{i}^n\), \(\hat{w}_{i}^{(1)}\), and \(\hat{w}_{i}^{(2)}\) denote the high-order corrected values of 
\(\bar{w}_{i}^n\), \(\bar{w}_{i}^{(1)}\), and \(\bar{w}_{i}^{(2)}\), respectively.
These corrected quantities are obtained by the HWENO correction procedure described above and are used in the SSP Runge--Kutta time discretization \eqref{CG}.

\noindent\textbf{Remark 1.}\quad
It is noteworthy that, for the compressible Euler equations, the HWENO reconstruction should be performed after applying characteristic decomposition to both the zero-order and first-order moments. Otherwise, spurious oscillations may arise for problems containing discontinuities~\cite{FanQiuZhao2025}.

\section{Treatment of reflective boundary conditions on curved boundaries}
\label{sec3}
\setcounter{equation}{0}
\setcounter{figure}{0}
\setcounter{table}{0}

In practical applications, one often encounters computational domains with non-rectangular or irregular geometries. 
For such problems, the treatment of boundaries becomes a major challenge, particularly in the presence of reflective boundary conditions. 
If the boundary conditions are not properly imposed, the numerical solution may deteriorate, and the residual may fail to converge for steady-state problems. 
Motivated by the approach in~\cite{KrivodonovaBerger2006}, this paper proposes a curved-boundary treatment method that preserves high-order accuracy.

The key idea in previous treatments of curved-boundary problems is how to prescribe the values in ghost cells. 
For example, the SILW method in~\cite{TanShu2010,Liu2024,ZhuJiangZhang2025,ZhuJiangZhaoZhang2026} uses a space-time transformation to determine the ghost-cell values. 
The method in~\cite{Ma2024} adopts a global mapping strategy, in which the whole computational domain is mapped onto a regular domain. 
In this way, the reflective boundary condition on a curved boundary is transformed into that on a straight boundary.

When we attempted to construct the ghost-cell values directly near curved boundaries, the boundary curvature caused geometric asymmetry between the ghost cells and their corresponding interior cells, introducing an $O(h^2)$ discrepancy.

In order to achieve high-order accuracy, we no longer construct ghost-cell values explicitly. 
Instead, at the curved reflective boundary, we only use the information from the interior of the computational domain together with the reflective boundary condition. 
Consequently, the curved-boundary treatment mainly involves two key issues: 
\begin{enumerate}
	\item How to select suitable reconstruction stencils near curved boundaries;
	
	\item How to construct the interior and exterior states at the boundary and subsequently compute the corresponding numerical fluxes.
\end{enumerate}

\subsection{One-Sided Fifth-Order HWENO Reconstruction near Curved Boundaries}
%?????????5?HWENO
\begin{figure}
	\centering
	\includegraphics[width=0.5\textwidth]{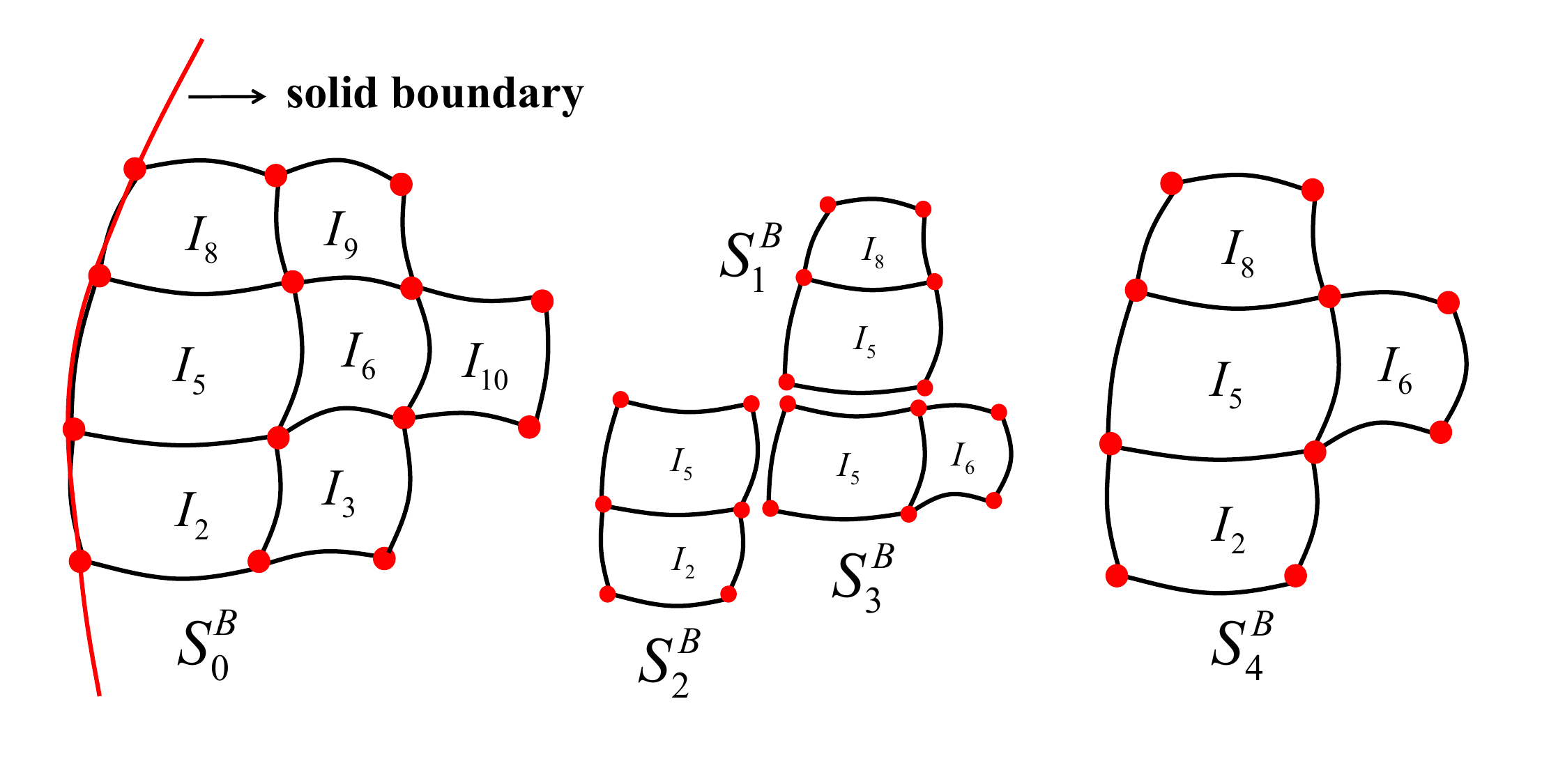}
	\caption{One-sided big stencil ${S_0^B}$ and small stencils ${S_1^B, S_2^B, S_3^B, S_4^B}$ for fifth-order HWENO reconstruction near a curved reflective boundary.}
	\label{dance}
\end{figure}

To address the first issue, we employ only the interior neighboring cells near the boundary, leading to a one-sided stencil. More precisely, the following stencils are adopted, as shown in Fig.~\ref{dance}, $S_0^B=\{I_2,I_3,I_5,I_6,I_8,I_9,I_{10}\},S_1^B=\{I_5,I_8\},S_2^B=\{I_5,I_2\},S_3^B=\{I_5,I_6\},S_4^B=\{I_2,I_5,I_6,I_8\}$. 

{\textbf{Step 1}}. Reconstruct a quartic polynomial $p^B_{0}(x,y)$ and four linear polynomials$\left \{p^B_{m}(x,y)\right \}_{m=1}^4$.

Similar to the preceding HWENO reconstruction procedure, we obtain a quartic polynomial $p^B_{0}(x, y)$ based on the big stencil $S_0^B$, exactly satisfying as follows:

\begin{equation}
	\frac{1}{A_k}
	\int_{I_k}
	p^B_0(x,y)
	\,dx\,dy
	=
	\bar{u}_k,
	\qquad
	k=2,3,5,6,8,9,10.
\end{equation}

and perform least square on the following conditions:
\begin{equation}
	\begin{aligned}
		\frac{1}{A_k}
		\int_{I_k}
		p^B_0(x,y)
		\frac{x-x_k}{\sqrt{A_k}}
		\,dx\,dy
		&=
		\bar{v}_k,
		\qquad
		k=2,3,6,8,9,10,
		\\[2mm]
		\frac{1}{A_k}
		\int_{I_k}
		p^B_0(x,y)
		\frac{y-y_k}{\sqrt{A_k}}
		\,dx\,dy
		&=
		\bar{w}_k,
		\qquad
		k=2,3,6,8,9,10.
	\end{aligned}
\end{equation}
and four linear polynomials $\left \{p^B_m(x,y)\right \}_{m=1}^4$ are approximated by a least-squares linear interpolation. Here, the conditions marked by $(\ast)$ are satisfied exactly, and the least square is performed for the conditions marked by $(+)$.
\begin{equation}
	\begin{aligned}
		(\ast)\quad &
		\frac{1}{A_{5}}\int_{I_{5}}p^B_m(x,y)\,dx\,dy
		=\bar{u}_{5},
		&\qquad (+)\quad &
		\frac{1}{A_{k}}\int_{I_{k}}p^B_m(x,y)\,dx\,dy
		=\bar{u}_{k},
		\\
		(+)\quad &
		\frac{1}{A_{k}}\int_{I_{k}}
		p^B_m(x,y)\frac{x-x_{k}}{\sqrt{A_{k}}}\,dx\,dy
		=\bar{v}_{k},
		&\qquad (+)\quad &
		\frac{1}{A_{k}}\int_{I_{k}}
		p^B_m(x,y)\frac{y-y_{k}}{\sqrt{A_{k}}}\,dx\,dy
		=\bar{w}_{k},
	\end{aligned}
\end{equation}
for $m=1$, $k=8$; $m=2$, $k=2$; $m=3$, $k=6$, and
\begin{equation}
	(\ast)\quad
	\frac{1}{A_5}\int_{I_5}p^B_4(x,y)\,dx\,dy=\bar{u}_5,
	\qquad
	(+)\quad
	\frac{1}{A_k}\int_{I_k}p^B_4(x,y)\,dx\,dy=\bar{u}_k,
	\qquad k=2,6,8.
\end{equation}

{\textbf{Step 2}}. Computation of the smoothness indicators $\left \{ \beta^B_m \right \}_{m=0}^4$. This Step follows the same procedure as Step 2 in Section 2.4.

{\textbf{Step 3}}. Calculate nonlinear weights based on linear weights and smoothness indicators. To measure the overall difference between the smoothness indicators$\left \{ \beta^B_m \right \}_{m=0}^4$, we use the parameter $\tau ^B$, is defined as
\begin{equation}
	\tau^B =\left (\frac{|\beta ^B_0-\beta ^B_1|+|\beta ^B_0-\beta ^B_2|+|\beta ^B_0-\beta ^B_3|+|\beta ^B_0-\beta ^B_4|}{4} \right ) ^2
\end{equation}

Immediately after that, we compute the nonlinear weights by
\begin{equation}
	\omega_m^B=\frac{\widetilde{\omega}_m^B}{\sum_{k=0}^{4}\widetilde{\omega}_k^B} , \widetilde{\omega}_m^B=\gamma_m^B\left(1+\frac{\tau^B}{(u_{\text{ave}}^B)^2 \beta_m^B +(u_{\text{ave}}^B)^4 \varepsilon } \right ), m=0,1,2,3,4
\end{equation}
where $\gamma_m^B$ is the linear weight, can be taken as any positive number and is required to satisfy $\sum_{m=0}^4\gamma_m^B=1$. In this paper, we usually take $\gamma_0^B=0.96,\gamma_1^B=\gamma_2^B=\gamma_3^B=\gamma_4^B=0.01$. And $\varepsilon =10^{-8}$ is to avoid zero denominator. Here $u_{\text{ave}}^B=\frac{\sum_{k\in S^B_0}|u_k|}{\text{card} S^B_0}+10^{-40}$, and $\text{card} S^B_0$ represents the count of elements in the set$S^B_0$ reference~\cite{ZhaoQiu2025}. This quantity is introduced to normalize the scale of the solution variables, thereby effectively suppressing spurious oscillations.

\noindent\textbf{Remark 1.}\quad
The overall procedure is the same as that of the HWENO reconstruction described in Section 2.4.

\begin{figure}
	\centering
	\includegraphics[width=0.5\textwidth]{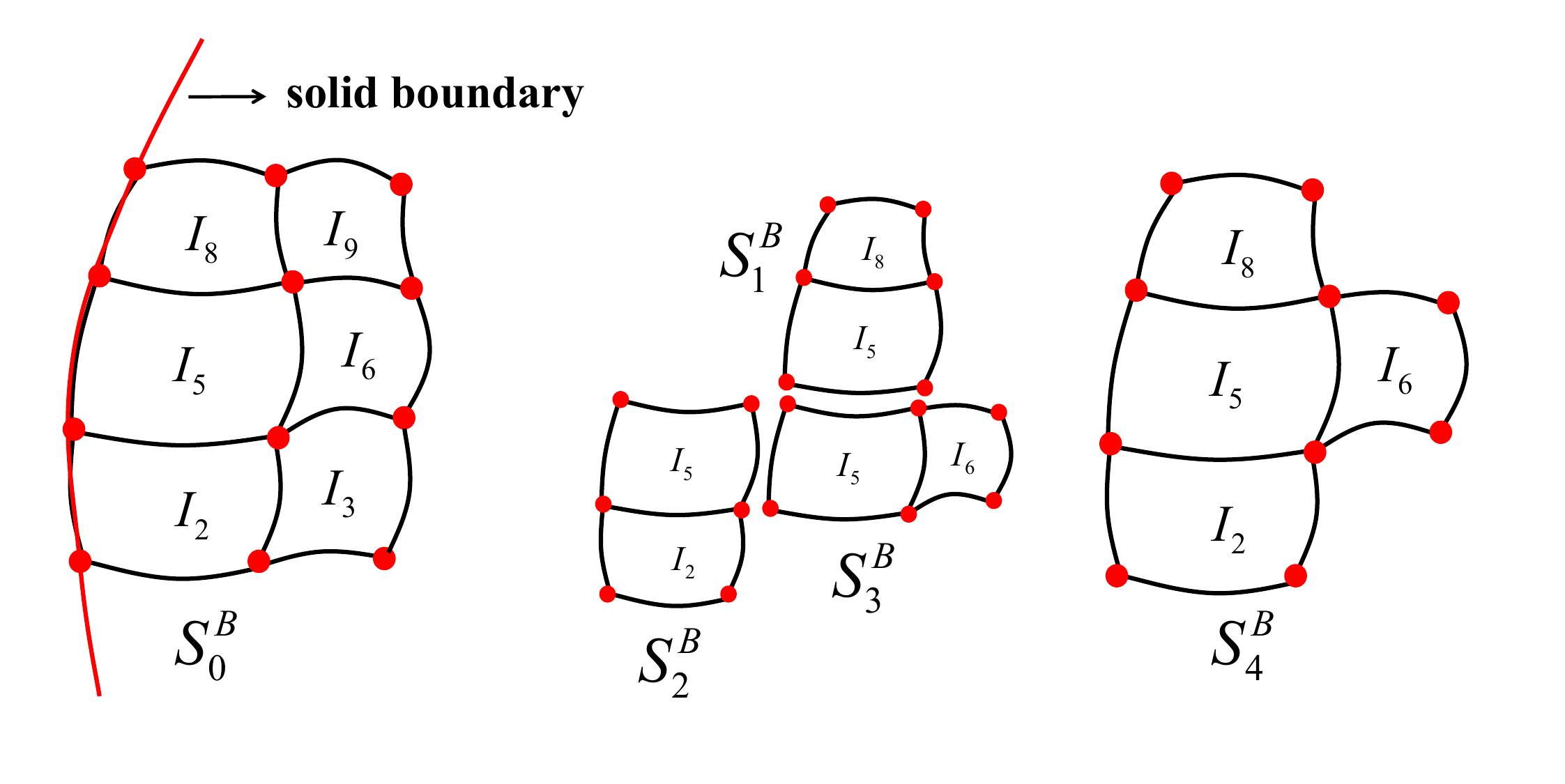}
	\caption{The straightforward one-sided HWENO reconstruction stencil}
	\label{moban_old}
\end{figure}

\noindent\textbf{Remark 2.}\quad
Here, we do not adopt the straightforward one-sided counterpart of the original HWENO reconstruction stencil, consisting of \(I_1\), \(I_2\), \(I_4\), \(I_5\), \(I_6\), \(I_8\), and \(I_9\) in Fig.~\ref{moban_old}. Although the resulting stencil contains 16 scalar constraints and is therefore formally sufficient for constructing a fifth-order reconstruction, numerical experiments indicate that this choice may lead to a loss of the designed order of accuracy and, in some cases, to an excessively large condition number of the linear system used for polynomial construction, which amplifies numerical errors and may consequently produce nonphysical negative pressures. Inspired by the stencil-selection strategy employed in the SILW procedure for polynomial extrapolation, we instead introduce the additional cell \(I_{10}\), which is selected along the reflection direction of the boundary. The resulting stencil is found to preserve the designed fifth-order accuracy.

\subsection{Construction of Interior and Exterior States at Reflective Boundaries}
\label{sec3.2}
Since a one-sided stencil is adopted, the construction of the interior and exterior states, and hence the corresponding numerical fluxes, at the boundary becomes a new issue. 
Following the treatment in~\cite{KrivodonovaBerger2006}, the interior state at each boundary quadrature point is obtained directly from the reconstruction polynomial. 
The exterior state is then constructed according to the reflective boundary condition by reflecting the normal component of the interior state. 
The corresponding numerical flux is computed based on these interior and exterior states. 
The detailed procedure is given as follows:

The interior state $U^{-}=[\rho^{-},\rho^{-} u^{-},\rho^{-} v^{-},E^{-}]$ at the boundary quadrature point is obtained from the reconstruction polynomial. At the boundary, we compute the outward unit normal vector at each boundary quadrature point and denote it by $\mathbf{n}_{gi},i=1,2,3,4$.

\begin{figure}
	\centering
	\includegraphics[width=0.5\textwidth]{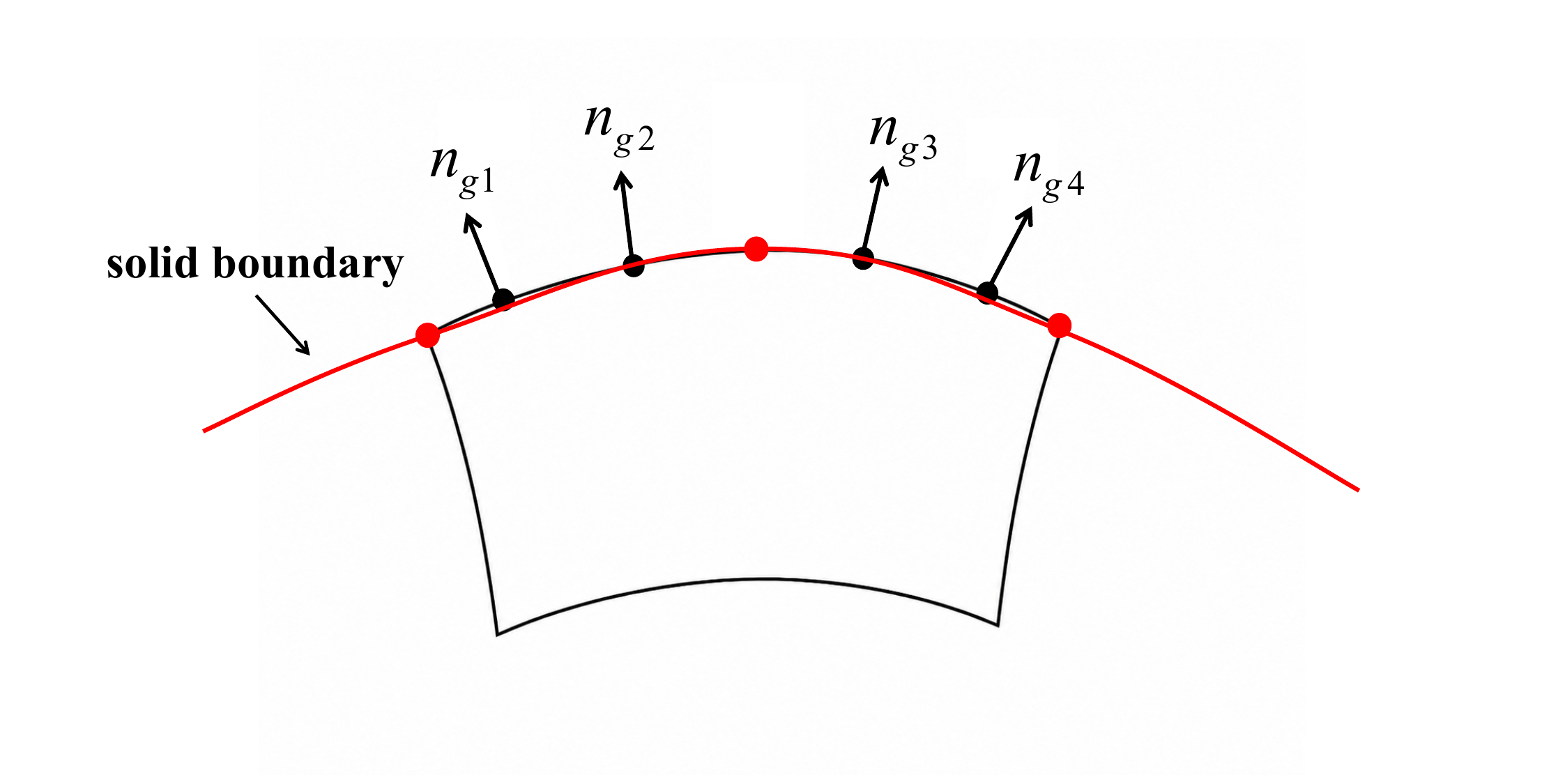}
	\caption{Curved mesh near a curved boundary, together with the Gauss points and the corresponding outward normal vectors.}
	\label{yangli}
\end{figure}

Now, the interior states at the boundary Gauss points, denoted by 
$U(\mathbf{x}_i)^{-}, i=1,2,3,4$, together with the corresponding outward unit normal vectors, are available. 
According to the reflective boundary condition $\mathbf{u}\cdot\mathbf{n}=0$, we define the exterior states $U(\mathbf{x}_i)^{+}, i=1,2,3,4$ at the boundary Gauss points as follows. We first define the interior normal velocity and tangential velocity.
\begin{equation}
	\label{un_}
	\mu^{-}=u^{-}\mathbf{n}_{g,x}+v^{-}\mathbf{n}_{g,y},
	\qquad
	\nu^{-}=-u^{-}\mathbf{n}_{g,y}+v^{-}\mathbf{n}_{g,x}.
\end{equation}

According to the reflective boundary condition, the exterior normal and tangential velocities are defined as:
\begin{equation}
	\label{un+}
	\mu^{+}=-\mu^{-},
	\qquad
	\nu^{+}=\nu^{-}.
\end{equation}

Then the exterior state $U^{+}$ can be written as:
\begin{equation}
	\label{U+}
	\rho^{+}=\rho^{-},
	\qquad
	u^{+}=\mu^{+}\mathbf{n}_{g,x}-\nu^{+}\mathbf{n}_{g,y},
	\qquad
	v^{+}=\mu^{+}\mathbf{n}_{g,y}+\nu^{+}\mathbf{n}_{g,x},
	\qquad
	E^{+}=E^{-}.
\end{equation}

Finally, the numerical flux at the boundary can be obtained by solving the Riemann problem $\text{riemann}(U^{-},U^{+},\mathbf{n}_{g})$. In this work, the corresponding boundary flux is computed using the HLLC approximate Riemann solver.

\section{Numerical tests}
\label{sec4}
\setcounter{equation}{0}
\setcounter{figure}{0}
\setcounter{table}{0}

{In this section, several numerical experiments are presented to assess the accuracy and robustness of the proposed fifth-order moment-based finite volume HWENO scheme on curved-edge meshes. We first consider several standard benchmark problems on perturbed curved-edge meshes, in order to verify that the proposed scheme achieves the designed order of accuracy for smooth solutions and to examine its robustness for problems containing discontinuities. Subsequently, we consider computational domains featuring curved boundaries to examine whether the scheme retains the designed order of accuracy for smooth solutions and to investigate its residual convergence for steady-state problems.}

\subsection{Tests in perturbed curved-edge meshes}

\begin{figure}
	\centering
	\includegraphics[width=0.8\textwidth]{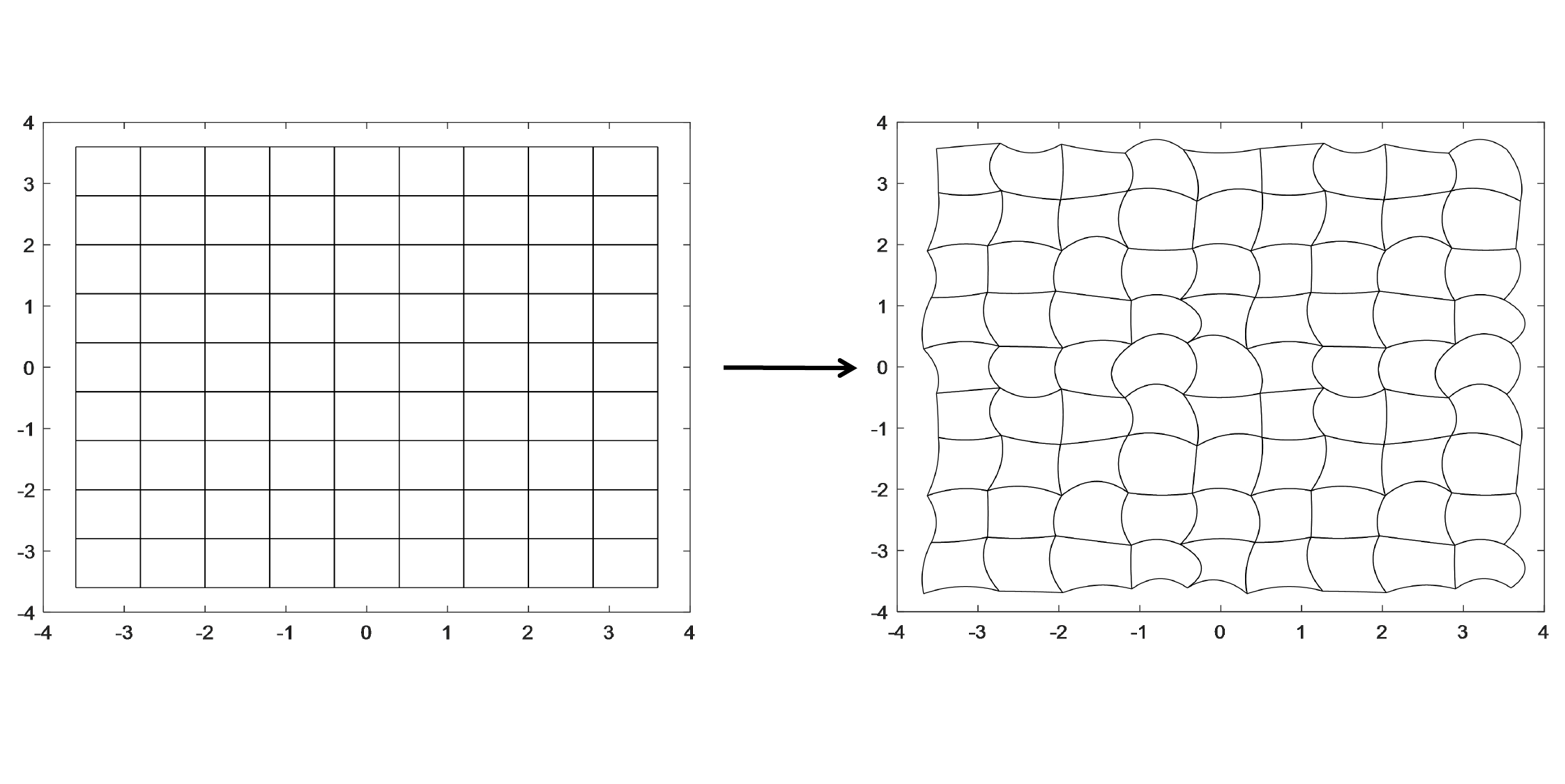}
	\caption{A quadratic curved-edge mesh generated from a uniform mesh by random perturbations.}
	\label{mesh}
\end{figure}

In this subsection, accuracy tests were carried out on perturbed curved-edge meshes. The results confirm that the proposed HWENO scheme preserves the designed fifth-order accuracy on perturbed curved-edge meshes. The curved-edge meshes used in this subsection are generated from a uniform mesh. Specifically, the vertices of the original uniform mesh are kept fixed, while the midpoint of each edge is randomly perturbed to form a curved edge, $\begin{bmatrix}
	x_{\text{mid}}^{\text{new}}\\
	y_{\text{mid}}^{\text{new}}
\end{bmatrix}
=\begin{bmatrix}
	x_{\text{mid}}\\
	y_{\text{mid}}
\end{bmatrix}
+\begin{bmatrix}
	\vartheta  x  \Delta x\\
	\vartheta  y  \Delta y
\end{bmatrix},\vartheta _{x/y}=k*(\text{rand}(0,1)-0.5)$, where \(k\) denotes the perturbation parameter, and we take \(k=0.2\) throughout this paper. In this paper, unless otherwise specified, whenever a rectangular computational domain such as 
\([x_1,x_2]\times[y_1,y_2]\) is mentioned, the corresponding mesh is understood to be a perturbed curved-edge mesh generated in the manner described above. A schematic illustration of the resulting curved-edge mesh is shown in Fig.~\ref{mesh}.

We then further consider problems defined on curved computational domains. In particular, we first test problems with outflow boundary conditions on curved-edge meshes. After that, steady-state problems with curved reflective boundaries are investigated separately, since the numerical treatment near such boundaries is more delicate; otherwise, the residual of steady-state problems may fail to converge, and the overall accuracy of the scheme may also be affected. To this end, accuracy tests for steady-state problems with curved reflective boundaries are included to examine whether the proposed boundary treatment can still preserve the expected fifth-order accuracy.

Before presenting the computed results, we first specify the parameters used throughout the numerical experiments. The CFL number is set to \(0.6\) for all test cases in this paper.

\noindent{\bf Example 4.1}  We first consider the accuracy of 2D linear scalar equation $u_t+u_x+u_y=0$. The initial condition is $u(x,y,0)=\sin(\pi(x+y))$ in the domain $[0,2]\times[0,2]$ with random perturbation and periodic boundary conditions in the \(x\)- and \(y\)-directions. The computational time is $T = 1$.

It can be observed from Table~\ref{table_scalar} that the proposed scheme attains fifth-order accuracy for two-dimensional linear scalar equation on perturbed curved-edge meshes.

\begin{table*}[htbp]
	\centering

	\captionsetup{
		format=centerlabel,
		justification=raggedright,
		singlelinecheck=false,
		labelfont=sc,
		textfont=it
	}
	
	\caption{2D linear scalar equation with the initial condition
		$u(x,y,0)=\sin\bigl(\pi(x+y)\bigr)$.
		$L^1$ and $L^\infty$ errors and convergence orders of the
		HWENO scheme at $T=1$ on different meshes with
		$N_x\times N_y$ cells.}
	\label{table_scalar}
	\medskip
	
	\renewcommand{\arraystretch}{1.12}
	
	\resizebox{\textwidth}{!}{%
		\begin{tabular}{@{}lcccccccc@{}}
			\toprule
			$N_x\times N_y$
			& \multicolumn{4}{c}{Quadratic curved-edge mesh}
			& \multicolumn{4}{c}{Uniform mesh} \\
			\cmidrule(lr){2-5}
			\cmidrule(lr){6-9}
			& $L^1$ error & Order & $L^\infty$ error & Order
			& $L^1$ error & Order & $L^\infty$ error & Order \\
			\midrule
			
			$40\times40$
			& 1.27E-05 & --   & 7.40E-04 & --
			& 2.84E-05 & --   & 1.17E-04 & --   \\
			
			$80\times80$
			& 3.24E-07 & 5.30 & 1.63E-06 & 5.51
			& 3.18E-07 & 5.41 & 1.64E-06 & 6.16 \\
			
			$120\times120$
			& 4.18E-08 & 5.05 & 1.79E-07 & 5.44
			& 3.64E-08 & 5.35 & 1.51E-07 & 5.89 \\
			
			$160\times160$
			& 9.91E-09 & 5.00 & 3.76E-08 & 5.43
			& 8.59E-09 & 5.02 & 3.23E-08 & 5.35 \\
			
			$200\times200$
			& 3.25E-09 & 5.00 & 1.15E-08 & 5.31
			& 2.81E-09 & 5.01 & 9.85E-09 & 5.32 \\
			
			$240\times240$
			& 1.30E-09 & 5.01 & 4.33E-09 & 5.35
			& 1.13E-09 & 5.00 & 3.72E-09 & 5.33 \\
			
			$280\times280$
			& 6.03E-10 & 5.00 & 1.89E-09 & 5.39
			& 5.22E-10 & 5.00 & 1.62E-09 & 5.37 \\
			
			$320\times320$
			& 3.10E-10 & 4.99 & 9.15E-10 & 5.43
			& 2.68E-10 & 4.99 & 7.89E-10 & 5.38 \\
			
			$360\times360$
			& 1.72E-10 & 4.98 & 4.90E-10 & 5.30
			& 1.49E-10 & 4.99 & 4.15E-10 & 5.46 \\
			
			\bottomrule
		\end{tabular}%
	}
\end{table*}

\noindent{\bf Example 4.2}  We consider 2D nonlinear Burgers' equation
\[
u_t+\left(\frac{u^2}{2}\right)_x+\left(\frac{u^2}{2}\right)_y=0,
\]
with the initial condition \(u(x,y,0)=0.5+\sin(\pi(x+y)/2)\) in the domain $[0,4]\times[0,4]$ with random perturbation and periodic boundary conditions in the \(x\)- and \(y\)-directions. Up to the final time \(T=0.5/\pi\), the solution is still smooth. 

It can be observed from Table~\ref{table_burgers} that the proposed scheme attains fifth-order accuracy for two-dimensional nonlinear Burgers' equation on perturbed curved-edge meshes. 

\begin{table*}[htbp]
	\centering

	\captionsetup{
		format=centerlabel,
		justification=raggedright,
		singlelinecheck=false,
		labelfont=sc,
		textfont=it
	}
	
	\caption{2D nonlinear Burgers' equation with the initial condition
		$u(x,y,0)=0.5+\sin\bigl(\pi(x+y)/2\bigr)$.
		$L^1$ and $L^\infty$ errors and convergence orders of the
		HWENO scheme at $T=0.5/\pi$ on different meshes with
		$N_x\times N_y$ cells.}
	\label{table_burgers}
	\medskip
	
	\renewcommand{\arraystretch}{1.12}
	
	\resizebox{\textwidth}{!}{%
		\begin{tabular}{@{}lcccccccc@{}}
			\toprule
			$N_x\times N_y$
			& \multicolumn{4}{c}{Quadratic curved-edge mesh}
			& \multicolumn{4}{c}{Uniform mesh} \\
			\cmidrule(lr){2-5}
			\cmidrule(lr){6-9}
			& $L^1$ error & Order & $L^\infty$ error & Order
			& $L^1$ error & Order & $L^\infty$ error & Order \\
			\midrule
			
			$40\times40$
			& 7.24E-05 & --   & 7.56E-04 & --
			& 6.68E-05 & --   & 5.84E-04 & --   \\
			
			$80\times80$
			& 2.91E-06 & 4.64 & 4.50E-05 & 4.07
			& 2.51E-06 & 4.73 & 3.12E-05 & 4.23 \\
			
			$120\times120$
			& 4.00E-07 & 4.89 & 6.96E-06 & 4.60
			& 3.35E-07 & 4.97 & 4.41E-06 & 4.82 \\
			
			$160\times160$
			& 9.82E-08 & 4.88 & 2.07E-06 & 4.21
			& 8.19E-08 & 4.90 & 1.07E-06 & 4.92 \\
			
			$200\times200$
			& 3.25E-08 & 4.95 & 6.69E-07 & 5.07
			& 2.69E-08 & 4.99 & 3.58E-07 & 4.91 \\
			
			$240\times240$
			& 1.32E-08 & 4.93 & 2.87E-07 & 4.65
			& 1.09E-08 & 4.96 & 1.45E-07 & 4.98 \\
			
			$280\times280$
			& 6.22E-09 & 4.90 & 1.49E-07 & 4.27
			& 5.06E-09 & 4.98 & 6.70E-08 & 4.99 \\
			
			$320\times320$
			& 3.21E-09 & 4.96 & 7.23E-08 & 5.39
			& 2.59E-09 & 5.01 & 3.43E-08 & 5.01 \\
			
			$360\times360$
			& 1.80E-09 & 4.91 & 4.05E-08 & 4.92
			& 1.44E-09 & 4.97 & 1.90E-08 & 5.02 \\
			
			\bottomrule
		\end{tabular}%
	}
\end{table*}

\noindent{\bf Example 4.3} We solve 2D compressible Euler equations
\[
\frac{\partial}{\partial t}
\begin{bmatrix}
	\rho\\
	\rho u\\
	\rho v\\
	E
\end{bmatrix}
+
\frac{\partial}{\partial x}
\begin{bmatrix}
	\rho u\\
	\rho u^2+p\\
	\rho uv\\
	u(E+p)
\end{bmatrix}
+
\frac{\partial}{\partial y}
\begin{bmatrix}
	\rho v\\
	\rho uv\\
	\rho v^2+p\\
	v(E+p)
\end{bmatrix}
=\mathbf{0},
\]
where \(\rho\) is the density, \(u\) and \(v\) are the velocities in the
\(x\)- and \(y\)-directions, respectively, \(E\) is the total energy and
\(p\) is the pressure. The initial condition is
\[
(\rho,u,v,p,\gamma)
=
\left(1+0.2\sin(\pi(x+y)),0.7,0.3,1,1.4\right),
\]
and the computational domain is \([0,4]\times[0,4]\) with random perturbation and periodic boundary
conditions in all directions. We compute the solution up to time \(T=2\), and
the exact solution is
\[
(\rho,u,v,p)
=
\left(1+0.2\sin(\pi(x+y-T)),0.7,0.3,1\right).
\]

The \(L^\infty\) and \(L^1\) errors are presented in Table~\ref{table_euler_ext},
showing that the proposed scheme attains fifth-order accuracy.

\begin{table*}[htbp]
	\centering

	\captionsetup{
		format=centerlabel,
		justification=raggedright,
		singlelinecheck=false,
		labelfont=sc,
		textfont=it
	}
	
	\caption{Example 4.3. 2D compressible Euler equations with the initial
		condition $(\rho,u,v,p)=(1+0.2\sin(\pi(x+y)),0.7,0.3,1)$.
		$L^1$ and $L^\infty$ errors and convergence orders of the
		HWENO scheme at $T=2$ on different meshes with
		$N_x\times N_y$ cells.}
	\label{table_euler_ext}
	\medskip
	
	\renewcommand{\arraystretch}{1.12}
	
	\resizebox{\textwidth}{!}{%
		\begin{tabular}{@{}lcccccccc@{}}
			\toprule
			$N_x\times N_y$
			& \multicolumn{4}{c}{Quadratic curved-edge mesh}
			& \multicolumn{4}{c}{Uniform mesh} \\
			\cmidrule(lr){2-5}
			\cmidrule(lr){6-9}
			& $L^1$ error & Order & $L^\infty$ error & Order
			& $L^1$ error & Order & $L^\infty$ error & Order \\
			\midrule
			
			$40\times40$
			& 1.30E-04 & --   & 6.69E-04 & --
			& 1.44E-04 & --   & 5.98E-04 & --   \\
			
			$80\times80$
			& 3.66E-06 & 5.15 & 2.96E-05 & 4.50
			& 3.84E-06 & 5.23 & 2.36E-05 & 4.66 \\
			
			$120\times120$
			& 4.78E-07 & 5.02 & 2.23E-06 & 6.38
			& 4.20E-07 & 5.46 & 2.08E-06 & 5.99 \\
			
			$160\times160$
			& 1.13E-07 & 5.00 & 4.36E-07 & 5.68
			& 9.77E-08 & 5.07 & 3.92E-07 & 5.80 \\
			
			$200\times200$
			& 3.71E-08 & 5.00 & 1.30E-07 & 5.43
			& 3.20E-08 & 5.01 & 1.13E-07 & 5.57 \\
			
			$240\times240$
			& 1.49E-08 & 5.00 & 4.95E-08 & 5.28
			& 1.28E-08 & 5.01 & 4.20E-08 & 5.43 \\
			
			$280\times280$
			& 6.91E-09 & 5.00 & 2.14E-08 & 5.43
			& 5.93E-09 & 5.01 & 1.84E-08 & 5.36 \\
			
			$320\times320$
			& 3.54E-09 & 5.00 & 1.05E-08 & 5.36
			& 3.04E-09 & 5.01 & 9.05E-09 & 5.32 \\
			
			$360\times360$
			& 1.96E-09 & 5.00 & 5.63E-09 & 5.27
			& 1.69E-09 & 5.00 & 4.85E-09 & 5.29 \\
			
			\bottomrule
		\end{tabular}%
	}
\end{table*}

Above, we performed accuracy tests on perturbed curved-edge meshes to verify the designed order of accuracy of the proposed scheme. We next consider problems involving discontinuities. Since the numerical results obtained on uniform meshes and quadratic curved-edge meshes are nearly indistinguishable for these test cases, only the results on quadratic curved-edge meshes are presented.

\begin{figure}
	\centering
	\includegraphics[width=0.5\textwidth]{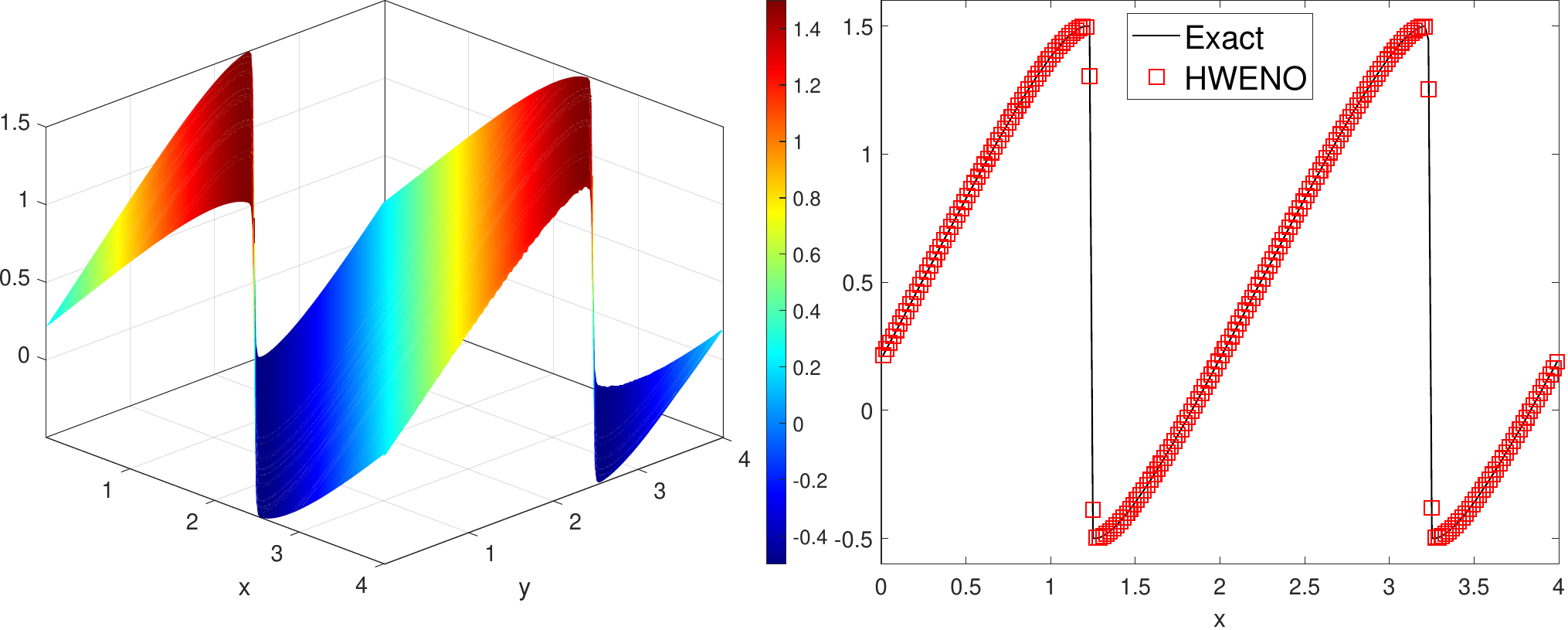}
	\caption{2D nonlinear Burgers' equation: initial data
		$u(x,y,0)=0.5+\sin(\pi(x+y)/2)$. HWENO scheme. $T=1.5/\pi$, $N_x= N_y=200$, the numerical solution(left), the numerical and exact solutionsat x = y(right).}
	\label{burgers}
\end{figure}

\noindent{\bf Example 4.4} We consider 2D nonlinear Burgers' equation
\[
u_t+\left(\frac{u^2}{2}\right)_x+\left(\frac{u^2}{2}\right)_y=0,
\]
with the initial condition \(u(x,y,0)=0.5+\sin(\pi(x+y)/2)\) in the domain $[0,4]\times[0,4]$ with random perturbation and periodic boundary conditions in the \(x\)- and \(y\)-directions. Up to the final time \(T=1.5/\pi\), the solution is discontinuous at this time. Therefore, the exact solution is obtained by Newton's iteration method. The numerical results are presented in Fig.~\ref{burgers}. It can be observed that the proposed scheme achieves high-resolution solutions on curved-edge meshes.

\begin{figure}
	\centering
	\includegraphics[width=0.8\textwidth]{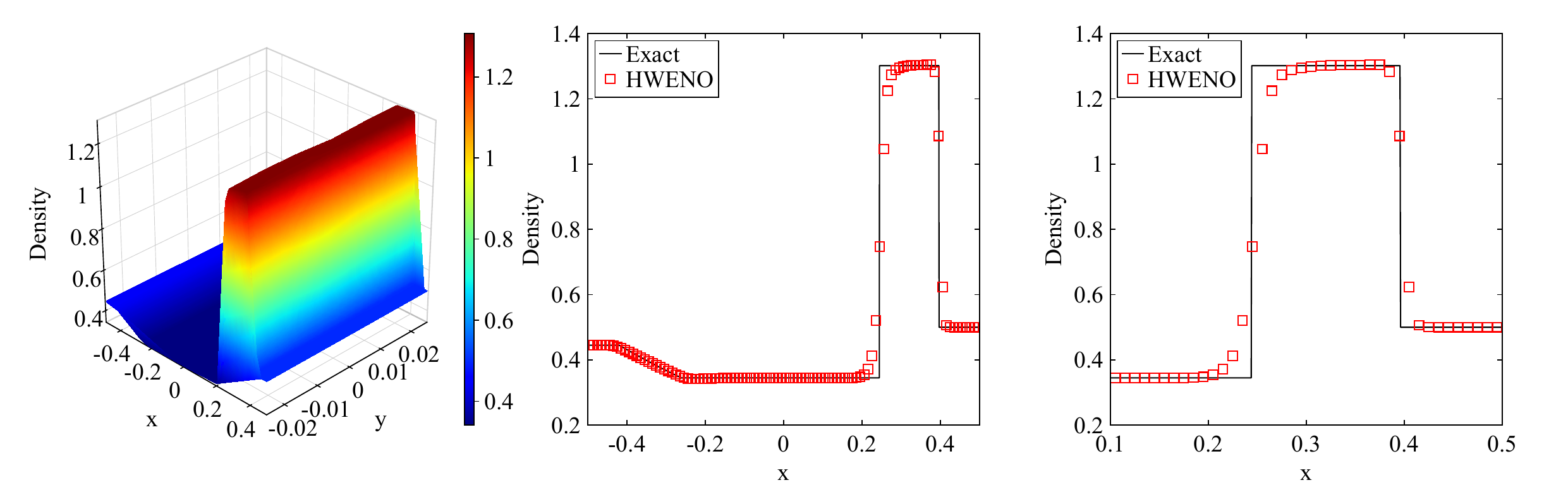}
	\caption{2D Lax problem: HWENO scheme. $T=0.16$, $N_x= 100, N_y=10$, the numerical solution(left), the numerical solution at $y=0$(middle and right).}
	\label{euler_Lax}
\end{figure}

\noindent{\bf Example 4.5}  We consider 2D Lax problem with the initial conditions:
\[
(\rho,u,v,p,\gamma)^T
=
\left\{
\begin{array}{l r c c c l}
	(0.445,\,0.698,\,0,\,3.528,\,1.4)^T, & -0.5 & <    & x & <    & 0,\\[1mm]
	(0.5,\,0,\,0,\,0.571,\,1.4)^T,       & 0    & \leq & x & \leq & 0.5.
\end{array}
\right.
\]
The computational domain for this problem is $[-0.5,0.5]\times[-0.05,0.05]$ with random perturbation and $N_x=100,N_y=10$. The final time is \(T=0.16\) and outflow and periodic boundary conditions are applied to the \(x\)- and \(y\)-directions, respectively. The computational results of density are shown at \(y=0\) in Fig.~\ref{euler_Lax}. It can be observed that the proposed scheme renders high-resolution and non-oscillatory shock transitions on curved-edge mesh.

\noindent{\bf Example 4.6} We solve the two-dimensional two blast wave problem with the initial conditions:
\[
(\rho,u,v,p,\gamma)^T
=
\left\{
\begin{array}{l r c c c l}
	(1,\,0,\,0,\,1000,\,1.4)^T, & 0   & \leq & x & <    & 0.1,\\[1mm]
	(1,\,0,\,0,\,0.01,\,1.4)^T, & 0.1 & \leq & x & <    & 0.9,\\[1mm]
	(1,\,0,\,0,\,100,\,1.4)^T,  & 0.9 & \leq & x & \leq & 1.
\end{array}
\right.
\]

\begin{figure}
	\centering
	\includegraphics[width=0.8\textwidth]{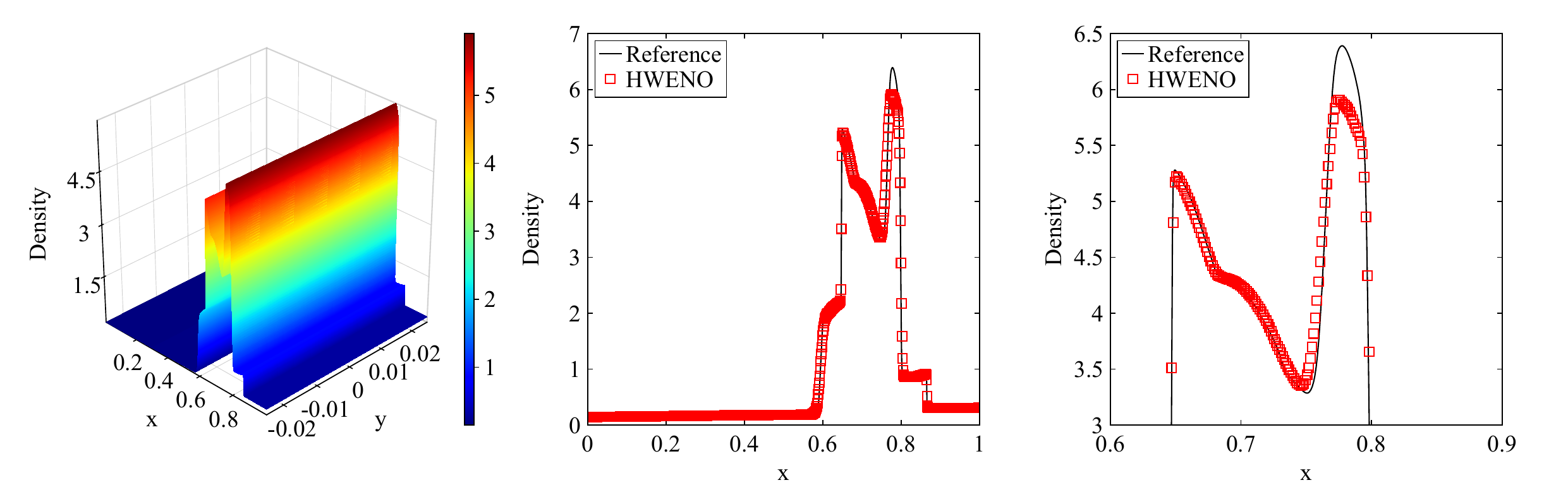}
	\caption{2D blast wave problem: HWENO scheme. $T=0.038$, $N_x= 800, N_y=8$, the numerical solution(left), the numerical solution at $y=0$(middle and right).}
	\label{euler_Blast}
\end{figure}

The computational domain is set as \([0,1]\times[-0.005,0.005]\) with random perturbation and $N_x=800,N_y=8$. The final time is \(T=0.038\) and reflective and periodic boundary conditions are applied to the \(x\)- and \(y\)-directions, respectively. In Fig.~\ref{euler_Blast}, we present the computed density profile at \(y=0\) obtained by the fifth-order HWENO scheme on the curved-edge mesh. The reference solution is obtained by the classical WENO scheme with 2001 grid points. It can be observed that the proposed scheme is close to the reference solution and produces very sharp shock transitions near strong shocks on curved-edge meshes.

\noindent{\bf Example 4.7} We solve the two-dimensional Shu--Osher problem with the initial conditions:
\[
(\rho,u,v,p,\gamma)^T
=
\left\{
\begin{array}{ll}
	(3.857143,\,2.629369,\,0,\,10.333333,\,1.4)^T,
	& -5\leq x<-4,\\[1mm]
	(1+0.2\sin(5x),\,0,\,0,\,1,\,1.4)^T,
	& -4\leq x\leq 5.
\end{array}
\right.
\]

\begin{figure}
	\centering
	\includegraphics[width=0.8\textwidth]{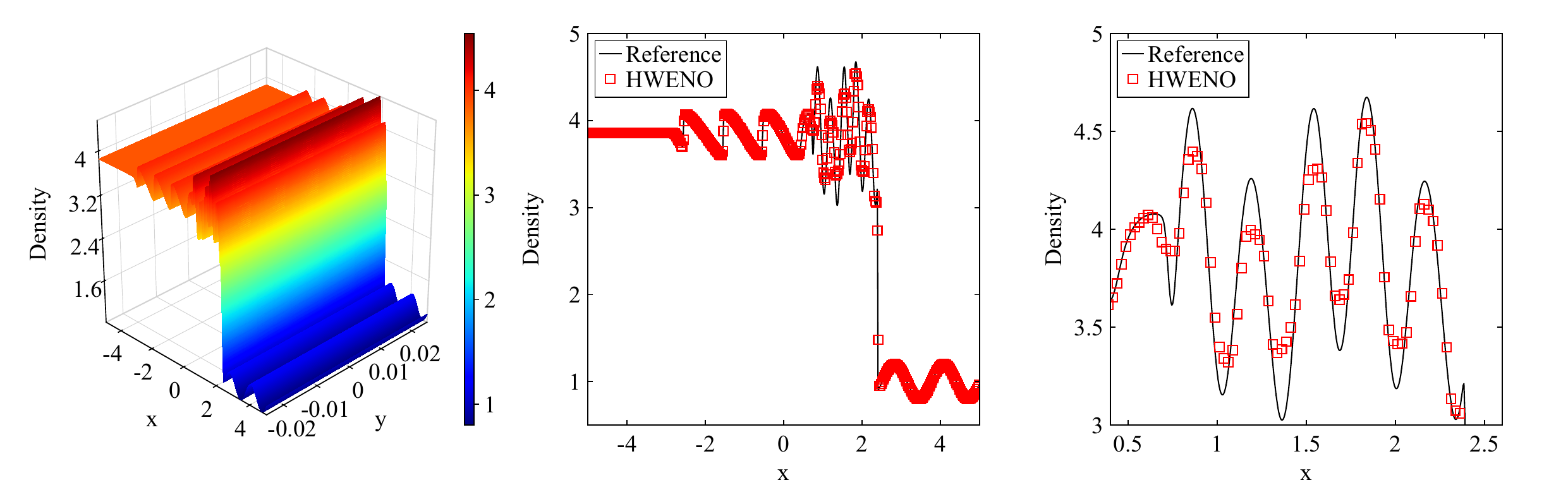}
	\caption{2D Shu--Osher problem: HWENO scheme. $T=1.8$, $N_x= 400, N_y=8$, the numerical solution(left), the numerical solution at $y=0$(middle and right).}
	\label{euler_Shuosher}
\end{figure}

The computational domain is set as \([-5,5]\times[-0.1,0.1]\) with random perturbation and $N_x=400,N_y=8$. The final time is \(T=1.8\) and outflow and periodic boundary conditions are applied to the \(x\)- and \(y\)-directions, respectively. In Fig.~\ref{euler_Shuosher}, we present the computed density profile at \(y=0\) obtained by the fifth-order HWENO scheme on the curved-edge mesh. The reference solution is obtained by the classical WENO scheme with 2001 grid points. From Fig.~\ref{euler_Shuosher}, we can see that the proposed scheme converges properly to the reference solution and captures fine scale structure of the solution, particularly at the high-frequency waves behind the shock on curved-edge meshes.

\noindent{\bf Example 4.8} We solve the double Mach reflection problem. The computational domain is set as \([0,4]\times[0,1]\) with random perturbation and the initial condition is
\[
(\rho,u,v,p,\gamma)
=
\left\{
\begin{array}{ll}
	\left(8,\,\dfrac{33}{4}\sin\left(\dfrac{\pi}{3}\right),\,
	-\dfrac{33}{4}\cos\left(\dfrac{\pi}{3}\right),\,116.5,\,1.4\right),
	& x<\dfrac{1}{6}+\dfrac{y}{\sqrt{3}},\\[2mm]
	(1.4,\,0,\,0,\,1,\,1.4),
	& \text{otherwise}.
\end{array}
\right.
\]

\begin{figure}
	\centering
	\includegraphics[width=0.8\textwidth]{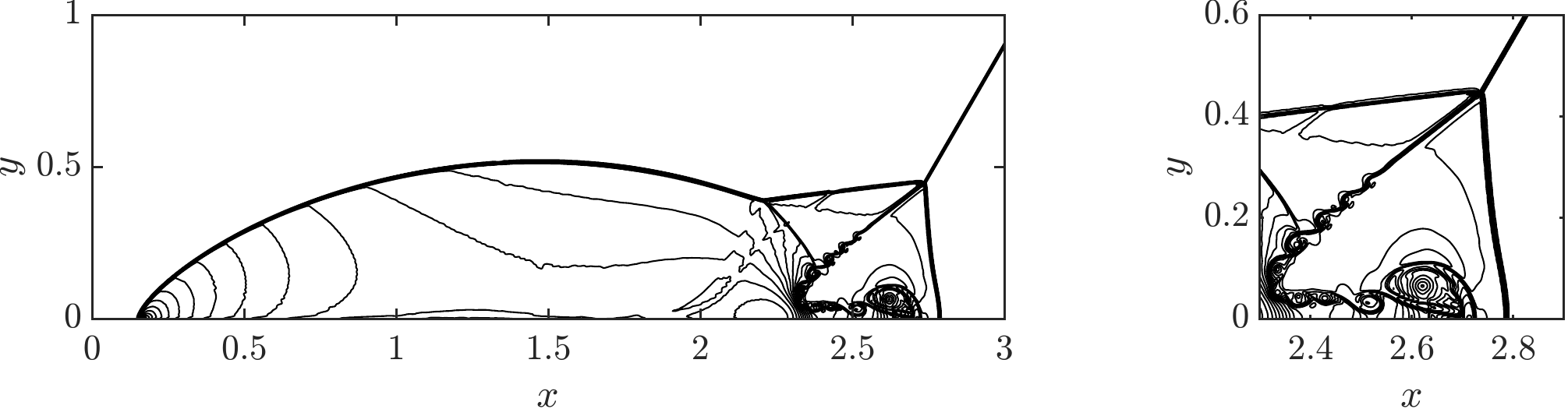}
	\caption{Double Mach reflection problem: HWENO scheme. $T=0.2$, $N_x=1600, N_y=400$. Contour plots of density with 40 equally spaced lines from 1.5 to 22.7(left), zoom-in density contours around the Mach stem(right).}
	\label{euler_shuangmahe}
\end{figure}

Inflow and outflow boundary conditions are applied to the left and right edges, respectively. The final time is $T=0.2$. An exact post-shock boundary condition is imposed along the bottom from \(x=0\) to \(x=\frac{1}{6}\), and the remaining bottom portion is subject to a reflection boundary condition. Additionally, the motion of a Mach 10 shock is applied at the top boundary. From Fig.~\ref{euler_shuangmahe}, we can see that the proposed scheme can capture the complicated flow structure well on curved-edge meshes.

For simplicity of the boundary treatment, no random perturbation is applied to the mesh near the reflective boundary in this example. Therefore, the treatment of curved reflective boundaries is not involved in this example. The proposed treatment for curved reflective boundaries will be demonstrated in the following examples.

\subsection{Tests on curved-boundary computational domains}
\label{subsec:curved_boundary}

In the previous examples, the curved-edge meshes are generated by perturbing
uniform rectangular meshes. We now turn to test problems whose computational
domains are intrinsically curved, in order to verify the effectiveness of the
proposed scheme on genuinely curved geometries. 

Examples 4.9 and 4.11 are steady-state
problems governed by
$\mathbf{F}_x + \mathbf{G}_y = \mathbf{0}$.
To solve such problems numerically, a pseudo-time derivative is introduced so
that the governing equation is rewritten as
$\mathbf{U}_t + \mathbf{F}_x + \mathbf{G}_y = \mathbf{0}$.
The steady-state solution is obtained by marching in pseudo-time until
$\mathbf{U}_t = \mathbf{0}$. In practical computations, we use the following
stopping criterion:
\begin{equation}\label{eq:residual}
	\lVert\mathbf{U}^{n+1} - \mathbf{U}^n\rVert
	= \frac{\displaystyle\sum_{i=1}^{N}\displaystyle\sum_{j=1}^{4}
		\lvert\mathbf{U}_i^{n+1}(j) - \mathbf{U}_i^{n}(j)\rvert}{4N}
	< \mathrm{tol},
	\qquad \mathrm{tol} = 10^{-15},
\end{equation}
where $N$ denotes the number of grid cells.

\medskip
\noindent{\bf Example 4.9.}
We consider an isentropic supersonic flow between two concentric circular arcs in the first quadrant, where the inner and outer radii are $r_i=1$ and $r_o=1.384$, respectively. This is an accuracy test designed to examine whether the proposed treatment for curved reflective boundaries can preserve the expected fifth-order accuracy. 

The exact density, velocity and pressure in terms of radius $r$ are given by:

\[
\begin{array}{lcl}
	\rho
	&=&
	\rho_i
	\left(
	1+\dfrac{\gamma-1}{2}M_i^2
	\left(
	1-\left(\dfrac{r_i}{r}\right)^2
	\right)
	\right)^{\frac{1}{\gamma-1}},\\[4mm]
	\|\mathbf{v}\|
	&=&
	\dfrac{c_iM_i}{r},
	\qquad
	p
	=
	\dfrac{\rho^\gamma}{\gamma},
\end{array}
\]
Here, \(c_i\) is the speed of sound on the inner circle. The Mach number on the inner circle is set to \(M_i=2.25\), and the density is set to \(\rho_i=1\).

\begin{figure}
	\centering
	\includegraphics[width=0.2\textwidth]{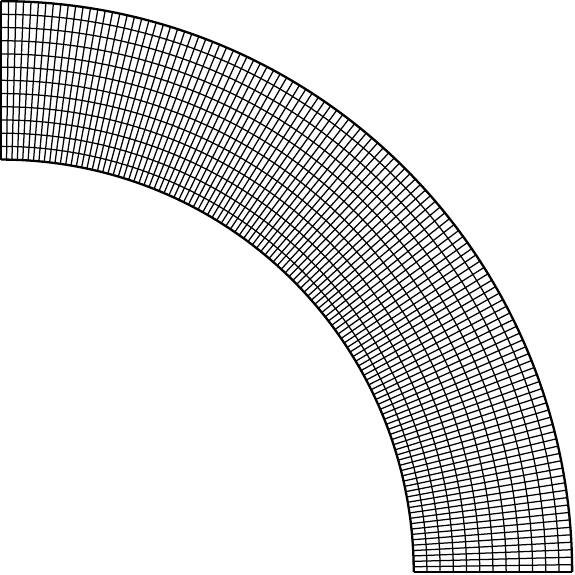}
	\caption{A representative $12\times120$ curved-edge mesh on the
		quarter-annular domain $r\in[1,1.384]$, $\theta\in[0,\frac{\pi}{2}]$.}
	\label{fig:annular_mesh}
\end{figure}

{For illustration, Fig.~\ref{fig:annular_mesh}
	shows a representative curved-edge mesh on the quarter-annular domain
	$r\in[1,1.384]$, $\theta\in[0,\frac{\pi}{2}]$. The mesh is constructed by
	dividing the radial and angular intervals into 12 and 120 equal parts,
	respectively, with circular mesh lines conforming to the curved boundaries.}

\begin{table*}[htbp]
	\centering
	
	\captionsetup{
		format=centerlabel,
		justification=raggedright,
		singlelinecheck=false,
		labelfont=sc,
		textfont=it
	}
	
	\caption{Comparison of $L^1$ and $L^\infty$ errors and convergence
		orders for the LF, Roe, HLL, and HLLC fluxes.}
	\label{table_euler_Supersonic_vortex}
	\medskip
	
	\renewcommand{\arraystretch}{1.12}
	
	\resizebox{\textwidth}{!}{%
		\begin{tabular}{@{}lcccccccc@{}}
			\toprule
			$N_r\times N_\theta$
			& \multicolumn{4}{c}{LF flux}
			& \multicolumn{4}{c}{Roe flux} \\
			\cmidrule(lr){2-5}
			\cmidrule(lr){6-9}
			& $L^1$ error & Order & $L^\infty$ error & Order
			& $L^1$ error & Order & $L^\infty$ error & Order \\
			\midrule
			
			$12\times120$
			& 3.02E-05 & --   & 7.95E-04 & --
			& 1.24E-06 & --   & 2.16E-05 & --   \\
			
			$16\times160$
			& 6.45E-06 & 5.36 & 2.41E-04 & 4.15
			& 1.95E-07 & 6.42 & 4.27E-06 & 5.63 \\
			
			$20\times200$
			& 2.13E-06 & 4.96 & 9.84E-05 & 4.01
			& 4.75E-08 & 6.34 & 1.25E-06 & 5.50 \\
			
			$24\times240$
			& 9.26E-07 & 4.58 & 5.02E-05 & 3.69
			& 1.52E-08 & 6.25 & 4.77E-07 & 5.29 \\
			
			$28\times280$
			& 4.76E-07 & 4.32 & 3.15E-05 & 3.03
			& 5.86E-09 & 6.19 & 2.15E-07 & 5.18 \\
			
			$32\times320$
			& 2.75E-07 & 4.12 & 2.16E-05 & 2.82
			& 2.58E-09 & 6.14 & 1.08E-07 & 5.17 \\
			
			$36\times360$
			& 1.73E-07 & 3.94 & 1.58E-05 & 2.65
			& 1.26E-09 & 6.08 & 5.87E-08 & 5.14 \\
			
			\midrule
			$N_r\times N_\theta$
			& \multicolumn{4}{c}{HLL flux}
			& \multicolumn{4}{c}{HLLC flux} \\
			\cmidrule(lr){2-5}
			\cmidrule(lr){6-9}
			& $L^1$ error & Order & $L^\infty$ error & Order
			& $L^1$ error & Order & $L^\infty$ error & Order \\
			\midrule
			
			$12\times120$
			& 2.95E-05 & --   & 7.72E-04 & --
			& 1.24E-06 & --   & 2.16E-05 & --   \\
			
			$16\times160$
			& 6.35E-06 & 5.34 & 2.35E-04 & 4.13
			& 1.95E-07 & 6.42 & 4.27E-06 & 5.63 \\
			
			$20\times200$
			& 2.11E-06 & 4.94 & 9.65E-05 & 3.99
			& 4.75E-08 & 6.34 & 1.25E-06 & 5.50 \\
			
			$24\times240$
			& 9.17E-07 & 4.57 & 4.98E-05 & 3.63
			& 1.52E-08 & 6.25 & 4.77E-07 & 5.29 \\
			
			$28\times280$
			& 4.72E-07 & 4.31 & 3.13E-05 & 3.02
			& 5.86E-09 & 6.19 & 2.15E-07 & 5.18 \\
			
			$32\times320$
			& 2.73E-07 & 4.11 & 2.15E-05 & 2.82
			& 2.58E-09 & 6.14 & 1.08E-07 & 5.17 \\
			
			$36\times360$
			& 1.72E-07 & 3.94 & 1.57E-05 & 2.64
			& 1.26E-09 & 6.08 & 5.87E-08 & 5.14 \\
			
			\bottomrule
		\end{tabular}%
	}
\end{table*}

\begin{figure}
	\centering
	\includegraphics[width=0.8\textwidth]{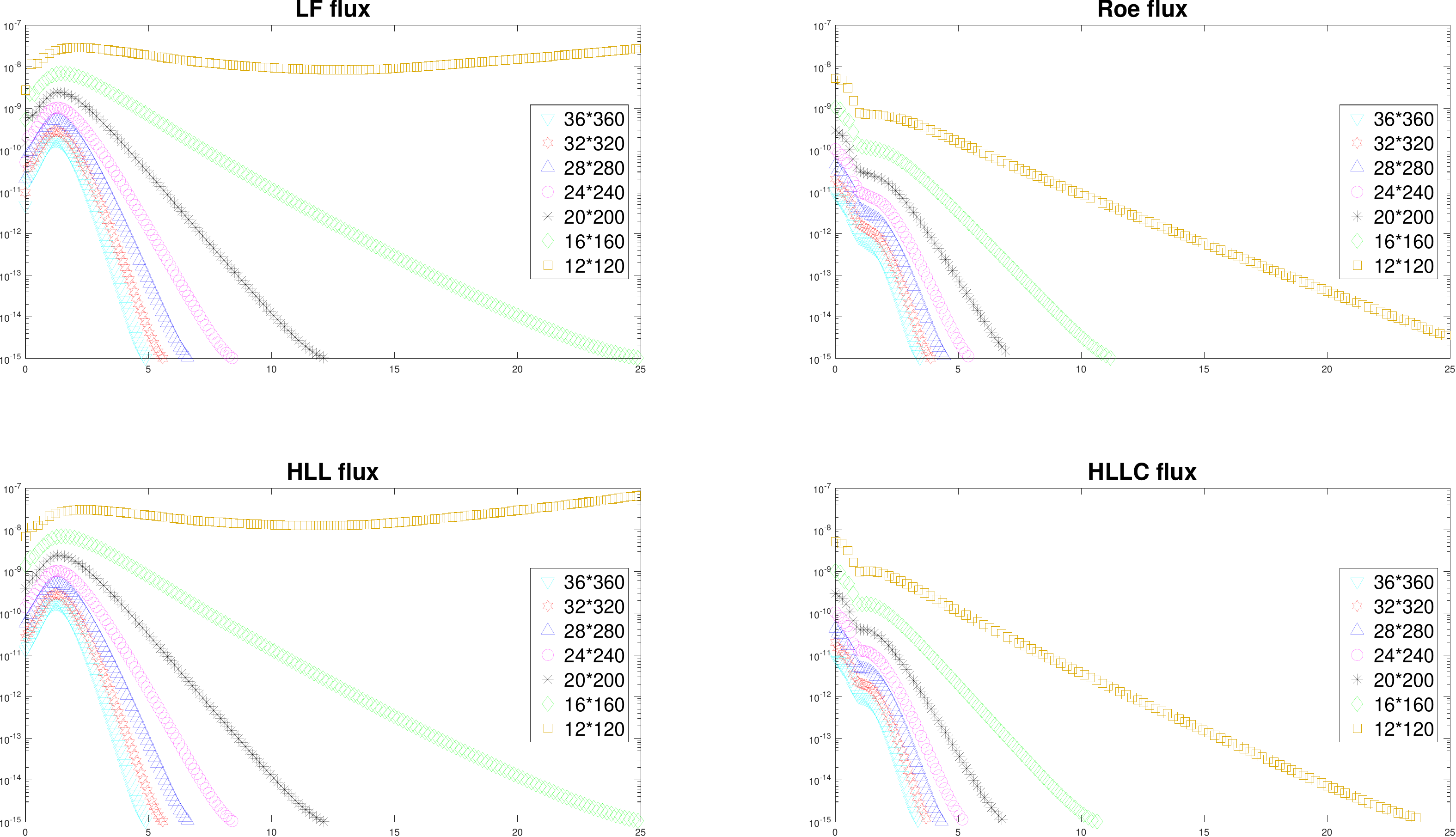}
	\caption{Supersonic vortex: convergence of the residual obtained with
			the HWENO scheme using the LF, Roe, HLL, and HLLC fluxes. From
			left to right and top to bottom, the four panels correspond to the
			LF, Roe, HLL, and HLLC fluxes, respectively.}
	\label{euler_cancha}
\end{figure}

As shown in Table~\ref{table_euler_Supersonic_vortex}, the proposed
curved reflective-boundary treatment achieves fifth-order accuracy when
combined with the Roe and HLLC fluxes. In contrast, a clear order
reduction is observed for the LF and HLL fluxes. It is worth noting
that the results obtained with the Roe and HLLC fluxes are not exactly
identical; however, they become nearly indistinguishable when reported
to three significant digits. Moreover, the residuals associated with
the Roe and HLLC fluxes converge noticeably faster than those associated
with the LF and HLL fluxes. It should be noted that, at the outflow boundary, the zeroth- and first-order moments in the ghost cells are obtained by extrapolating the reconstruction polynomials from interior cells of the computational domain. Directly applying the outflow boundary treatment commonly used on uniform meshes would lead to a loss of the designed order of accuracy in the $L^\infty$ norm.

\medskip
\noindent{\bf Example 4.10.}
We consider the polar Shu--Osher problem. The computational domain is
$(r,\theta) \in [1,16]\times[0,\frac{\pi}{2}]$. The initial condition is
\[
(\rho,u,v,p)
=
\left\{
\begin{array}{ll}
	\left(3.857143,\; 2.629369\dfrac{x}{r},\;
	2.629369\dfrac{y}{r},\; 10.33333\right),
	& r < 7,\\[3mm]
	(1 + 0.2\sin(5r),\, 0,\, 0,\, 1),
	& r \geq 7,
\end{array}
\right.
\]
where $r = \sqrt{x^2 + y^2}$, with $\gamma = 1.4$ and the final time
$T = 1.8$. For polar-coordinate problems of this type, a common approach is
to transform the governing equations from $(t,x,y)$ to $(t,r,\theta)$ and
then map the computational domain onto a rectangular domain, thereby avoiding
the treatment of curved-edge cells. In the present work, however, we directly
generate a quadratic curved-edge mesh in the sector-shaped domain and use
this test problem to examine the performance of the proposed scheme on such a
genuinely curved geometry.

\begin{figure}[htbp]
	\centering
	\includegraphics[width=0.8\textwidth]{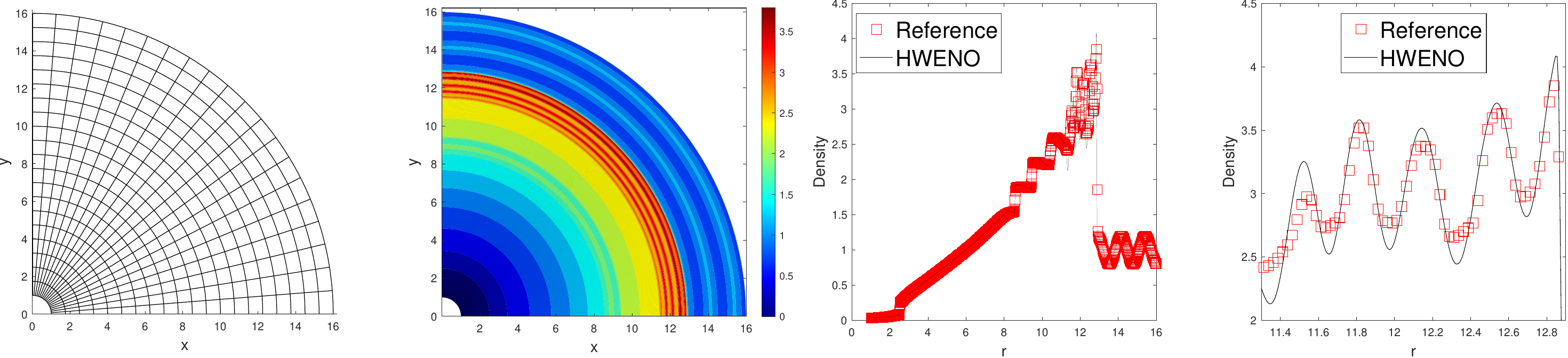}
	\caption{Polar Shu--Osher problem: HWENO scheme. $T=1.8$,
		$N_r = 600$, $N_\theta = 600$.}
	\label{euler_polar_shuosher}
\end{figure}

At the inner and outer circular boundaries, $r = 1$ and $r = 16$, outflow
boundary conditions are imposed. On the two straight boundaries,
$\theta = 0$ and $\theta = \frac{\pi}{2}$, tangential outflow boundary
conditions are applied. We use $600\times 600$ cells to compute this problem.
The reference solution is obtained by the third-order WENO scheme with
$1800\times 600$ cells. The numerical results are presented in
Fig.~\ref{euler_polar_shuosher}. In the plots of grid and density contour, we
observe good radial symmetry. The non-oscillatory property is well reflected
in the scatter plot of density.

\medskip
\noindent{\bf Example 4.11.}
We solve the steady-state problem of hypersonic flow past a cylinder. The
computational domain is
$(r,\theta) \in [0.5,1.5]\times[-\frac{\pi}{2},\frac{\pi}{2}]$ and the
initial condition is
\[
(\rho,u,v,p)
=
\left\{
\begin{array}{ll}
	(1,\, 0,\, 0,\, 1),       & r < 1.48,\\[1mm]
	(1,\, -5,\, 0,\, 1/1.4),  & r \geq 1.48,
\end{array}
\right.
\]
where $r = \sqrt{x^2 + y^2}$, with $\gamma = 1.4$. The same pseudo-time
approach and stopping criterion~\eqref{eq:residual} as described above are
employed.

\begin{figure}[htbp]
	\centering
	\includegraphics[width=0.8\textwidth]{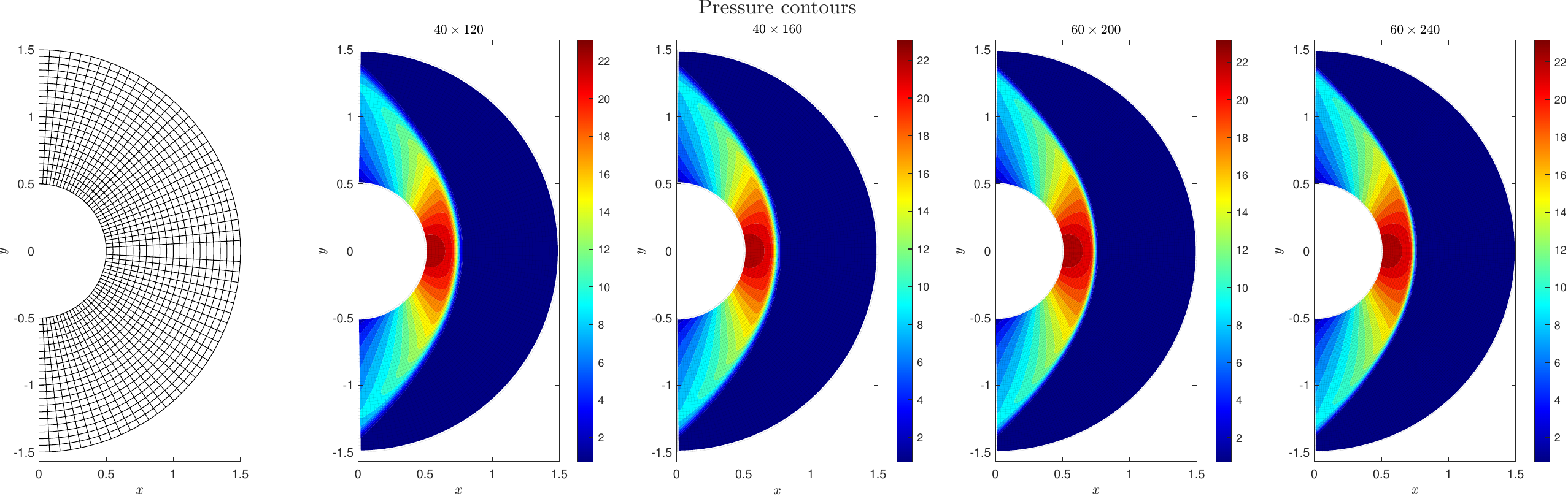}
	\caption{Hypersonic flow past a cylinder: HWENO scheme.
		Pressure contours for $Ma = 5$. From left to right: $20\times60$ mesh;\; 
		$N_r = 40$, $N_\theta = 120$;\; $N_r = 40$, $N_\theta = 160$;\;
		$N_r = 60$, $N_\theta = 200$;\; $N_r = 60$, $N_\theta = 240$.}
	\label{euler_yuanzhu}
\end{figure}

\begin{figure}[htbp]
	\centering
	\includegraphics[width=0.5\textwidth]{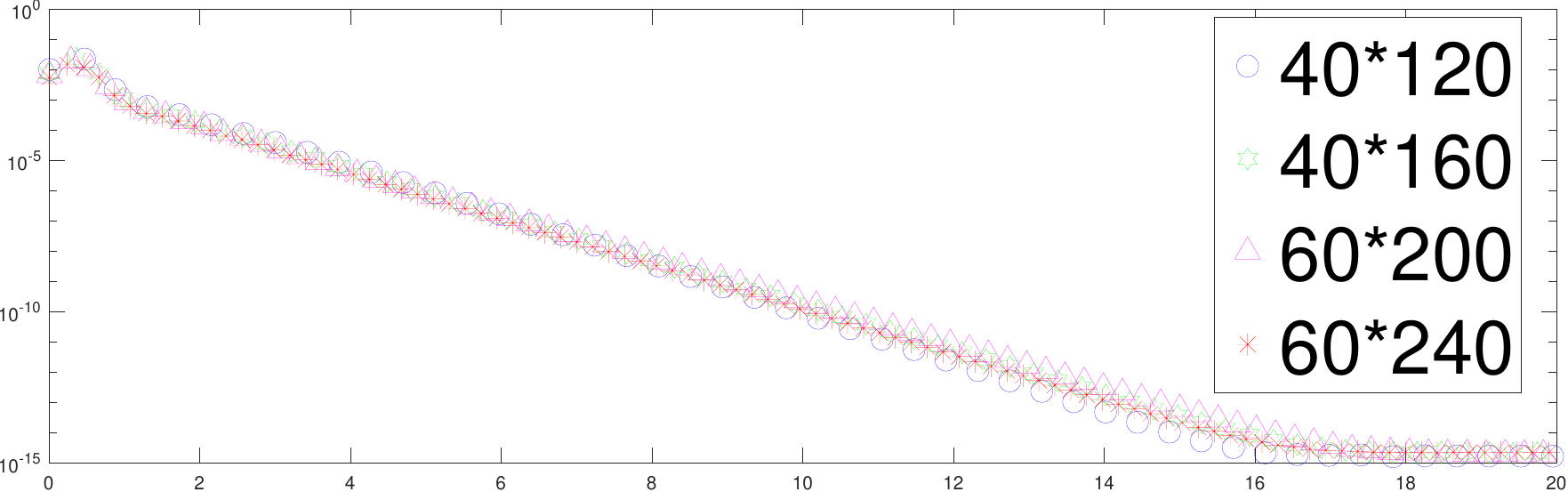}
	\caption{Hypersonic flow past a cylinder: HWENO scheme on
		different meshes. Convergence of the residual.}
	\label{euler_yuanzhu_cancha}
\end{figure}

A reflective boundary condition is applied at the surface of the cylinder and
an inflow boundary condition is applied at the outer boundary. The numerical
results are presented in Fig.~\ref{euler_yuanzhu} and
Fig.~\ref{euler_yuanzhu_cancha}. The proposed scheme captures the strong bow
shock at high Mach number and avoids the carbuncle
phenomenon~\cite{PandolfiDAmbrosio2001}.

It is worth noting that, for such steady-state problems, the treatment of
curved reflective boundary conditions is crucial. If it is not handled
properly, the residual may fail to converge. In this test, the curved
reflective boundary condition is treated using the one-sided reconstruction
and reflective-state construction described in Section~\ref{sec3}.

\section{Concluding remarks}
\label{sec5}
\setcounter{equation}{0}
\setcounter{figure}{0}
\setcounter{table}{0}

{In this paper, we have developed a fifth-order finite-volume HWENO
scheme for hyperbolic conservation laws on two-dimensional curved-edge
meshes. Specifically the moment-based HWENO reconstruction is extended to curved-edge meshes, and a new
set of one-sided stencils is designed near curved boundaries to
accommodate reflective boundary conditions. Building on these
stencils, we further propose a boundary treatment that avoids
explicit ghost-cell construction. To further clarify the influence of the
numerical flux on boundary accuracy, we perform an
analysis of the numerical-flux dissipation projected onto the
contact/shear subspace. The analysis reveals that approximate
Riemann solvers resolving only acoustic waves (Lax--Friedrichs, HLL)
introduce excessive dissipation near reflective walls, leading to
order degradation; in contrast, solvers that individually resolve
the contact wave (Roe, HLLC) preserve the designed fifth-order accuracy.}

{Numerical experiments demonstrate the performance of the proposed
	method. Specifically, for smooth problems on perturbed curved-edge
	meshes, the scheme achieves the designed fifth-order accuracy.
	Furthermore, for non-smooth benchmark problems, including Burgers',
	Lax, blast waves, Shu--Osher, and double Mach reflection, the scheme
	captures shocks and complex wave structures without significant
	spurious oscillations. Finally, tests on genuinely curved
	computational domains confirm that the method can be applied
	directly to curved geometries without a global coordinate
	transformation. In particular, the supersonic vortex test verifies
	that the proposed boundary treatment preserves fifth-order accuracy
	near curved reflective walls.}
%\bigodot
%\bigskip
\appendix
\section{Details of the Quadratic Curved-Cell Mapping and Jacobian}
\label{app:cell_mapping}

For completeness, we give the explicit coefficients of the quadratic curved-cell mapping
used in Eq.~\eqref{map}. Let \((x_m,y_m)\), \(m=1,\ldots,8\), denote the four vertices
and the four edge midpoints of a curved quadrilateral cell \(I_i\) in Fig.\ref{qu}. The local mapping is
defined by
\begin{equation}
	\begin{pmatrix}
		x\\
		y
	\end{pmatrix}
	=
	\boldsymbol{\Phi}_{i}(\xi,\eta)
	=
	\begin{pmatrix}
		a_{1}^{S} +a_{2}^{S} \xi +a_{3}^{S} \eta +a_{4}^{S} \xi \eta
		+a_{5}^{S} \xi^{2} +a_{6}^{S} \eta ^{2}
		+a_{7}^{S} \xi^{2} \eta +a_{8}^{S} \xi \eta^{2}\\[1mm]
		b_{1}^{S} +b_{2}^{S} \xi +b_{3}^{S} \eta +b_{4}^{S} \xi \eta
		+b_{5}^{S} \xi^{2} +b_{6}^{S} \eta ^{2}
		+b_{7}^{S} \xi^{2} \eta +b_{8}^{S} \xi \eta^{2}
	\end{pmatrix}.
\end{equation}
The coefficients in the \(x\)-component are
\begin{equation}
	\left\{
	\begin{array}{ll}
		a_{1}^{S} = - \dfrac{x_{1} }{4} + \dfrac{x_{2} }{2} - \dfrac{x_{3} }{4}
		+ \dfrac{x_{4} }{2}  - \dfrac{x_{5} }{4}  + \dfrac{x_{6} }{2}
		- \dfrac{x_{7} }{4}  + \dfrac{x_{8} }{2},\\\\
		a_{2}^{S} = -x_{2} + x_{6},\\\\
		a_{3}^{S} = x_{4} - x_{8},\\\\
		a_{4}^{S} = x_{1}  - x_{3}  + x_{5}  - x_{7},\\\\
		a_{5}^{S} = x_{1}  + x_{3}  - 2x_{4}  + x_{5}  + x_{7}  - 2x_{8},\\\\
		a_{6}^{S} = x_{1}  - 2x_{2}  + x_{3}  + x_{5}  - 2x_{6}  + x_{7},\\\\
		a_{7}^{S} = - 2x_{1}  + 2x_{3}  - 4x_{4}  + 2x_{5}  - 2x_{7}  + 4x_{8},\\\\
		a_{8}^{S} = - 2x_{1}  + 4x_{2}  - 2x_{3}  + 2x_{5}  - 4x_{6}  + 2x_{7}.
	\end{array}
	\right.
\end{equation}
Similarly, the coefficients in the \(y\)-component are
\begin{equation}
	\left\{
	\begin{array}{ll}
		b_{1}^{S} = - \dfrac{y_{1} }{4} + \dfrac{y_{2} }{2} - \dfrac{y_{3} }{4}
		+ \dfrac{y_{4} }{2}  - \dfrac{y_{5} }{4}  + \dfrac{y_{6} }{2}
		- \dfrac{y_{7} }{4}  + \dfrac{y_{8} }{2},\\\\
		b_{2}^{S} = -y_{2} + y_{6},\\\\
		b_{3}^{S} = y_{4} - y_{8},\\\\
		b_{4}^{S} = y_{1}  - y_{3}  + y_{5}  - y_{7},\\\\
		b_{5}^{S} = y_{1}  + y_{3}  - 2y_{4}  + y_{5}  + y_{7}  - 2y_{8},\\\\
		b_{6}^{S} = y_{1}  - 2y_{2}  + y_{3}  + y_{5}  - 2y_{6}  + y_{7},\\\\
		b_{7}^{S} = - 2y_{1}  + 2y_{3}  - 4y_{4}  + 2y_{5}  - 2y_{7}  + 4y_{8},\\\\
		b_{8}^{S} = - 2y_{1}  + 4y_{2}  - 2y_{3}  + 2y_{5}  - 4y_{6}  + 2y_{7}.
	\end{array}
	\right.
\end{equation}

The derivatives of the mapping are
\begin{equation}
	\frac{\partial \boldsymbol{\Phi}_{i}}{\partial \xi}
	=
	\begin{pmatrix}
		a_2^S+a_4^S\eta +2a_5^S\xi +2a_7^S\xi\eta+a_8^S\eta^2\\
		b_2^S+b_4^S\eta +2b_5^S\xi +2b_7^S\xi\eta+b_8^S\eta^2
	\end{pmatrix},
\end{equation}
and
\begin{equation}
	\frac{\partial \boldsymbol{\Phi}_{i}}{\partial \eta}
	=
	\begin{pmatrix}
		a_3^S+a_4^S\xi+2a_6^S\eta+a_7^S\xi^2+2a_8^S\xi\eta\\
		b_3^S+b_4^S\xi+2b_6^S\eta+b_7^S\xi^2+2b_8^S\xi\eta
	\end{pmatrix}.
\end{equation}
Therefore, the Jacobian determinant is
\begin{equation}
	J_i(\xi,\eta)
	=
	\det\left(
	\frac{\partial \boldsymbol{\Phi}_{i}}{\partial(\xi,\eta)}
	\right)
	=
	\det
	\begin{pmatrix}
		\dfrac{\partial x}{\partial \xi} & \dfrac{\partial x}{\partial \eta}\\[2mm]
		\dfrac{\partial y}{\partial \xi} & \dfrac{\partial y}{\partial \eta}
	\end{pmatrix}.
\end{equation}
Its explicit polynomial form is
\begin{equation}
	\begin{split}
		J_i(\xi,\eta)
		=&\,
		(a_2^Sb_3^S-a_3^Sb_2^S)\\
		&+
		(a_2^Sb_4^S-a_4^Sb_2^S+2a_5^Sb_3^S-2a_3^Sb_5^S)\xi\\
		&+
		(a_4^Sb_3^S-a_3^Sb_4^S+2a_2^Sb_6^S-2a_6^Sb_2^S)\eta\\
		&+
		2(a_2^Sb_8^S-a_8^Sb_2^S+2a_5^Sb_6^S-2a_6^Sb_5^S
		+a_7^Sb_3^S-a_3^Sb_7^S)\xi\eta\\
		&+
		(a_2^Sb_7^S-a_7^Sb_2^S+2a_5^Sb_4^S-2a_4^Sb_5^S)\xi^2\\
		&+
		(a_8^Sb_3^S-a_3^Sb_8^S+2a_4^Sb_6^S-2a_6^Sb_4^S)\eta^2\\
		&+
		(a_7^Sb_4^S-a_4^Sb_7^S+4a_5^Sb_8^S-4a_8^Sb_5^S)\xi^2\eta\\
		&+
		(a_4^Sb_8^S-a_8^Sb_4^S+4a_7^Sb_6^S-4a_6^Sb_7^S)\xi\eta^2\\
		&+
		2(a_5^Sb_7^S-a_7^Sb_5^S)\xi^3\\
		&+
		2(a_8^Sb_6^S-a_6^Sb_8^S)\eta^3\\
		&+
		3(a_7^Sb_8^S-a_8^Sb_7^S)\xi^2\eta^2 .
	\end{split}
\end{equation}

\section{Dissipation of Contact and Shear Modes}
\label{app:contact_shear_dissipation}

\setcounter{equation}{0}
\setcounter{figure}{0}
\setcounter{table}{0}

{In this appendix, we analyze the dissipation of contact and shear modes
introduced by the LF, Roe, HLL, and HLLC fluxes near a reference state
with zero normal velocity. First we derive the projected dissipation
operators for the LF, Roe, and HLL fluxes. Then we examine the HLLC
flux using perturbations in the contact/shear subspace and obtain a
local dissipation bound under a Lipschitz continuity assumption.
The resulting estimates show that the LF and HLL fluxes introduce
$O(c)$ dissipation, whereas the Roe and HLLC fluxes introduce
$O(|\mu|)$ dissipation. These results support the boundary-cell
accuracy analysis in the main text.}

\subsection{Lax--Friedrichs Flux}
\label{appB:LF_flux}

The LF flux is given by
\begin{equation}\label{eq:appB_LF_flux}
	\widehat{\mathbf F}_{\mathrm{LF}}
	=
	\frac{1}{2}
	\left(
	\mathbf F_{n,L}
	+
	\mathbf F_{n,R}
	\right)
	-
	\frac{1}{2}\alpha
	\left(
	\mathbf U_R-\mathbf U_L
	\right).
\end{equation}
The LF dissipation speed is chosen as
\begin{equation}\label{eq:appB_LF_speed}
	\alpha
	=
	\max_{K=L,R}
	\left(
	|\mu_K|+c_K
	\right).
\end{equation}
At the zero-normal-velocity reference state,
\[
\mu_L=\mu_R=0,
\qquad
c_L=c_R=c,
\]
and hence
\begin{equation}\label{eq:appB_LF_speed_zero}
	\alpha(0,0)
	=
	\max_{K=L,R}c_K
	=
	c.
\end{equation}
Therefore, the dissipation operator is
\begin{equation}\label{eq:appB_LF_operator}
	D_{\hat F}^{\mathrm{LF}}
	=
	\alpha I.
\end{equation}
At zero normal velocity, we consequently obtain
\begin{equation}\label{eq:appB_LF_projection}
	D_{\hat F}^{\mathrm{LF}}(0,0)P_{ld}
	=
	cP_{ld}.
\end{equation}
It follows that
\begin{equation}\label{eq:appB_LF_order}
	\left\|
	D_{\hat F}^{\mathrm{LF}}P_{ld}
	\right\|
	=
	O(c).
\end{equation}
Hence, the LF flux applies acoustic-scale dissipation to the
contact/shear modes.

\subsection{Roe Flux}
\label{appB:Roe_flux}

The Roe flux is
\begin{equation}\label{eq:appB_Roe_flux}
	\widehat{\mathbf F}_{\mathrm{Roe}}
	=
	\frac{1}{2}
	\left(
	\mathbf F_{n,L}
	+
	\mathbf F_{n,R}
	\right)
	-
	\frac{1}{2}
	|A_n|
	\left(
	\mathbf U_R-\mathbf U_L
	\right),
\end{equation}
where
\begin{equation}\label{eq:appB_Roe_abs_matrix}
	|A_n|
	=
	R|\Lambda|R^{-1},
	\qquad
	|\Lambda|
	=
	\operatorname{diag}
	\left\{
	|\mu-c|,
	|\mu|,
	|\mu|,
	|\mu+c|
	\right\}.
\end{equation}
Here, ${\mu}$ denotes the Roe-averaged normal velocity.
The two eigenvalues associated with the contact and shear modes are
both equal to $|{\mu}|$. Therefore,
\begin{equation}\label{eq:appB_Roe_projection}
	D_{\hat F}^{\mathrm{Roe}}P_{ld}
	=
	|A_n|P_{ld}
	=
	\widetilde R
	\begin{pmatrix}
		|{\mu}|&0\\
		0&|{\mu}|
	\end{pmatrix}
	\widetilde R^{-1}.
\end{equation}
Consequently,
\begin{equation}\label{eq:appB_Roe_bound}
	\left\|
	D_{\hat F}^{\mathrm{Roe}}P_{ld}
	\right\|
	\leq
	\|\widetilde R\|
	\|\widetilde R^{-1}\|
	|{\mu}|
	\leq
	C|\mu|
	=O(|\mu|).
\end{equation}
Thus, the Roe flux applies dissipation proportional to the propagation
speed of the contact/shear modes.

In particular,
\begin{equation}\label{eq:appB_Roe_zero}
	D_{\hat F}^{\mathrm{Roe}}(0,0)P_{ld}=0.
\end{equation}

\subsection{HLL Flux}
\label{appB:HLL_flux}

The HLL flux is given by
\begin{equation}\label{eq:appB_HLL_flux}
	\widehat{\mathbf F}_{\mathrm{HLL}}
	=
	\frac{
		S_R\mathbf F_{n,L}
		-
		S_L\mathbf F_{n,R}
		+
		S_LS_R
		\left(
		\mathbf U_R-\mathbf U_L
		\right)
	}{
		S_R-S_L
	}.
\end{equation}
Linearization around
\(\mathbf U_L=\mathbf U_R=\overline{\mathbf U}\) gives the dissipation
operator
\begin{equation}\label{eq:appB_HLL_operator}
	D_{\hat F}^{\mathrm{HLL}}
	=
	\frac{
		(S_R+S_L)A_n
		-
		2S_LS_RI
	}{
		S_R-S_L
	}.
\end{equation}

At \(\mu=0\), the contact/shear subspace satisfies
\[
A_nP_{ld}=0.
\]
Hence,
\begin{equation}\label{eq:appB_HLL_projection}
	D_{\hat F}^{\mathrm{HLL}}P_{ld}
	=
	-\frac{2S_LS_R}{S_R-S_L}P_{ld}.
\end{equation}
Using
\[
S_L=-c,
\qquad
S_R=c,
\]
we obtain
\begin{equation}\label{eq:appB_HLL_coefficient}
	-\frac{2S_LS_R}{S_R-S_L}
	=
	-\frac{2(-c)c}{c-(-c)}
	=
	c.
\end{equation}
Therefore,
\begin{equation}\label{eq:appB_HLL_order}
	D_{\hat F}^{\mathrm{HLL}}P_{ld}
	=
	cP_{ld},
	\qquad
	\left\|
	D_{\hat F}^{\mathrm{HLL}}P_{ld}
	\right\|
	=
	O(c).
\end{equation}
Although the physical propagation speed of the contact/shear modes is
zero at \(\mu=0\), the HLL flux still applies acoustic-scale dissipation
because it does not resolve the contact wave separately.

\subsection{HLLC Flux}
\label{appB:HLLC_flux}

For the HLLC flux, consider the reference state
\[
\mathbf U_L=\mathbf U_R=\overline{\mathbf U},
\qquad
\mu_L=\mu_R=0,
\qquad
p_L=p_R=p.
\]
Using the HLLC pressure estimate,
\begin{equation}\label{eq:appB_HLLC_pressure}
	p^*
	=
	\frac{1}{2}
	\left[
	p_L+p_R+
	(\mu_L-\mu_R)c^*\rho^*
	\right]
	=
	p,
\end{equation}
while the contact-wave speed is
\begin{equation}\label{eq:appB_HLLC_contact_speed}
	S_*
	=
	\frac{1}{2}
	\left[
	\mu_L+\mu_R+
	\frac{p_L-p_R}{c^*\rho^*}
	\right]
	=
	0.
\end{equation}
Since \(p^*=p_K\), the wave-speed coefficients satisfy
\[
\operatorname{coef}_K=1,
\qquad K=L,R,
\]
and hence
\begin{equation}\label{eq:appB_HLLC_outer_speeds}
	S_L=-c_L,
	\qquad
	S_R=c_R.
\end{equation}

Substituting \(\mu_K=0\) and \(S_*=0\) into the HLLC intermediate
state gives
\begin{equation}\label{eq:appB_HLLC_star_state}
	\rho_K^*=\rho_K,
	\qquad
	\mathbf v_K^*=\mathbf v_K,
	\qquad
	E_K^*=E_K,
	\qquad K=L,R.
\end{equation}
Therefore,
\[
\mathbf U_K^*=\mathbf U_K.
\]
The HLLC star-region flux is
\begin{equation}\label{eq:appB_HLLC_star_flux}
	\mathbf F_K^*
	=
	\begin{pmatrix}
		\rho_K^*S_*\\
		\rho_K^*S_*u_K^*+p^*n_1\\
		\rho_K^*S_*v_K^*+p^*n_2\\
		(E_K^*+p^*)S_*
	\end{pmatrix}.
\end{equation}
Using \(S_*=0\), we obtain
\begin{equation}\label{eq:appB_HLLC_star_flux_zero}
	\mathbf F_K^*
	=
	\begin{pmatrix}
		0\\
		pn_1\\
		pn_2\\
		0
	\end{pmatrix}
	=
	\mathbf F_n(\overline{\mathbf U}),
	\qquad K=L,R.
\end{equation}

Let $z\in\operatorname{Range}(P_{ld})$, and consider the perturbation
\begin{equation}\label{eq:appB_HLLC_perturbation}
	\mathbf U_L(\varepsilon)
	=
	\overline{\mathbf U}
	-\frac{\varepsilon}{2}z,
	\qquad
	\mathbf U_R(\varepsilon)
	=
	\overline{\mathbf U}
	+\frac{\varepsilon}{2}z.
\end{equation}
Since $z$ is a contact/shear direction, its first-order variations of
the pressure and normal velocity vanish. Hence,
\begin{equation}\label{eq:appB_HLLC_ld_properties}
	\mathrm{d}p(\overline{\mathbf U})[z]=0,
	\qquad
	\mathrm{d}\mu(\overline{\mathbf U})[z]=0.
\end{equation}
Differentiating the HLLC pressure and contact-wave-speed formulas at
the reference state gives
\begin{equation}\label{eq:appB_HLLC_pressure_speed_derivative}
	\left.\frac{\mathrm d p^*}{\mathrm d\varepsilon}\right|_{\varepsilon=0}=0,
	\qquad
	\left.\frac{\mathrm d S_*}{\mathrm d\varepsilon}\right|_{\varepsilon=0}=0.
\end{equation}
Indeed, all terms containing variations of $c^*$ and $\rho^*$ are
multiplied by either $\mu_L-\mu_R$ or $p_L-p_R$, both of which vanish at
the reference state. Since $S_*(0)=0$, direct differentiation of the
HLLC star-region flux yields
\begin{equation}\label{eq:appB_HLLC_flux_derivative}
	\left.\frac{\mathrm d}{\mathrm d\varepsilon}
	\widehat{\mathbf F}_{\mathrm{HLLC}}
	\left(\mathbf U_L(\varepsilon),\mathbf U_R(\varepsilon)\right)
	\right|_{\varepsilon=0}
	=\mathbf 0.
\end{equation}
Differentiating with respect to \(\varepsilon\) yields
\begin{equation}\label{eq:appB_HLLC_chain_rule}
	0
	=
	-\frac{1}{2}
	\frac{\partial\widehat{\mathbf F}_{\mathrm{HLLC}}}
	{\partial\mathbf U_L}z
	+
	\frac{1}{2}
	\frac{\partial\widehat{\mathbf F}_{\mathrm{HLLC}}}
	{\partial\mathbf U_R}z.
\end{equation}
Using the definition of the HLLC dissipation operator,
\begin{equation}\label{eq:appB_HLLC_dissipation_operator}
	D_{\hat F}^{\mathrm{HLLC}}
	=
	\left.
	\frac{\partial\widehat{\mathbf F}_{\mathrm{HLLC}}}
	{\partial\mathbf U_L}
	\right|_{(\overline{\mathbf U},\overline{\mathbf U})}
	-
	\left.
	\frac{\partial\widehat{\mathbf F}_{\mathrm{HLLC}}}
	{\partial\mathbf U_R}
	\right|_{(\overline{\mathbf U},\overline{\mathbf U})}.
\end{equation}
we obtain
\begin{equation}\label{eq:appB_HLLC_zero_dissipation}
	D_{\hat F}^{\mathrm{HLLC}}(0,0)z=0.
\end{equation}
Since \(z\) is arbitrary in \(P_{ld}\),
\begin{equation}\label{eq:appB_HLLC_zero_projection}
	D_{\hat F}^{\mathrm{HLLC}}(0,0)P_{ld}=0.
\end{equation}

Finally, by the Lipschitz continuity of the HLLC dissipation operator
with respect to $(\mu_L,\mu_R)$ near $(0,0)$, there exists a constant
$C>0$ such that
\begin{equation}\label{eq:appB_HLLC_bound}
	\left\|D_{\hat F}^{\mathrm{HLLC}}(\mu_L,\mu_R)P_{ld}\right\|
	\leq C\left(|\mu_L|+|\mu_R|\right)
	=O(|\mu|),
\end{equation}
where $|\mu|$ denotes the local normal-velocity scale.

%%%% Bibliography  %%%%%%%%%%

\end{document}